\documentclass{amsart}
\usepackage{amscd,amssymb}
\usepackage{amsmath}
\usepackage{graphicx}
\usepackage{algorithm}
\usepackage{algpseudocode}
\usepackage{float}
\usepackage{mathrsfs}

\usepackage[all,hyperref]{paper}
\makeatletter\@ifpackageloaded{backref}{\renewcommand*{\backref}[1]{}\renewcommand*{\backrefalt}[4]{}}{}\makeatother
\usepackage{tikz}
\usetikzlibrary{calc}

\usepackage{mathtools}
\definecolor{ftgreen}{rgb}{0,0.39,0}

\usepackage{pgfplots}
\usepgfplotslibrary{groupplots}
\usepackage{pgfplotstable}
\pgfplotsset{compat=1.18}
\usepackage{graphicx}

\def\exampleoneplots{results}
\def\weakcsv{results/example1_oit_weak_scaling.csv}
\def\strongcsv{results/example1_oit_strong_scaling.csv}

\pgfplotsset{
  example one row/.style={
    width=0.45\textwidth,height=0.34\textwidth,
    grid=major,
    tick label style={font=\scriptsize},
    label style={font=\footnotesize},
    title style={font=\footnotesize},
    legend style={font=\scriptsize,draw=none,fill=white,column sep=5pt},
    legend pos=north east,
  },
  keep rows/.style 2 args={
    x filter/.code={%
      \edef\rowvalue{\thisrow{#1}}%
      \edef\wantedvalue{#2}%
      \ifx\rowvalue\wantedvalue\else\fi
    },
    unbounded coords=discard,filter discard warning=false,
  },
}
\pgfplotstableread[col sep=comma]{\strongcsv}\strongdata
\pgfplotstablegetelem{0}{ranks}\of\strongdata
\edef\strongbaseline{\pgfplotsretval}
\pgfplotstablegetelem{0}{total_seconds}\of\strongdata
\edef\strongtotal{\pgfplotsretval}

\providecommand{\tria}{\mathcal{T}}
\providecommand{\nodes}{\mathcal{N}}
  
\providecommand{\cL}{\mathcal{L}}

\def\R{\mathbb{R}} %

\def\dx{\,\mathrm{d}x}
\def\dt{\,\mathrm{d}t}
\def\ds{\,\mathrm{d}s}

\makeatletter\AddToHook{env/tikzpicture/begin}{\def\SK@@label#1>#2\SK@{}}\makeatother
\AtBeginDocument{\definecolor{red}{gray}{0}\definecolor{ftgreen}{gray}{0}\definecolor{suppcol}{gray}{0}}
\begin{document}

\author[M.~Crocoll]{Michael Crocoll}
\author[R.~Maier]{Roland Maier}
\address[M.~Crocoll, R.~Maier]{Institute for Applied and Numerical Mathematics, Karlsruhe Institute of Technology, Englerstr.~2, 76131 Karlsruhe, Germany}
\email{\{michael.crocoll,roland.maier\}@kit.edu}
\author[J.\ Storn]{Johannes Storn}
\address[J.~Storn]{Faculty of Mathematics \& Computer Science, Institute of Mathematics, Leipzig University, Augustusplatz 10, 04109 Leipzig, Germany}
\email{johannes.storn@uni-leipzig.de}

\title{A parallel-in-time solver via orthogonal decompositions}

\begin{abstract}
We derive a parallel-in-time solver for parabolic PDEs based on an orthogonal decomposition of the underlying function spaces. The resulting scheme incorporates independent local fine-scale corrections into a global space-time formulation on a coarse temporal grid. Algebraically, this reduction amounts to static condensation in time. 
The variational derivation identifies the proper norm of the condensed problem, which is then used to construct a preconditioner resulting in a optimally preconditioned MINRES scheme.
\end{abstract}



\maketitle

\section{Introduction}
When solving parabolic problems with fine temporal resolution or over long simulation intervals, sequential time stepping becomes the computational bottleneck. This motivates parallel-in-time solvers suited for modern computer architectures. Among the best-known examples is the parareal algorithm introduced by Lions, Maday, and Turinici \cite{LionsMadayTurinici01}. Alternative approaches include multiple shooting and space-time multigrid \cite{Gan15}, space-time variational formulations \cite{NeuS19,VenetieWesterdiep21,DieningStevensonStorn25}, as well as temporal Schur-complement formulations~\cite{BadiaOlm18}, often leading to the same or closely related algorithms; see \cite{GanderWuZhou25} for a detailed review.
In this paper, we suggest a further approach: We develop a parallel-in-time method based on an orthogonal decomposition of the function spaces in a space-time variational formulation of the heat equation. The decomposition yields a coarse temporal problem together with independent fine-scale correction problems on the coarse time intervals.
Although algebraically this can be seen as a Schur-complement formulation, our approach allows us to directly characterize the norms governing the stability of the condensed problem, providing precise criteria for robust preconditioning.
We use these characterizations to design preconditioners leading to mesh-independent spectral bounds.

We consider the following problem: Let $Q = J \times \Omega$ be the time-space cylinder with time interval $J = (0,\mathfrak T)$ for some final time $\mathfrak T > 0$ and a bounded Lipschitz domain $\Omega \subset \mathbb{R}^d$. 
Furthermore, let ${\mathfrak a} \in L^\infty(J,L^\infty(\Omega;\mathbb{R}^{d\times d}_\textup{sym}))$ be a given coefficient with constants~$0<c_{\mathfrak a} \leq C_{\mathfrak a} < \infty$ satisfying
\begin{equation}
\label{eq:CoeffUniformBound}
    c_{\mathfrak a}\lvert\xi\rvert^2 \leq \xi^\top{\mathfrak a}(t,x)\,\xi \leq C_{\mathfrak a}\lvert\xi\rvert^2 \qquad \text{for all~}\xi\in\mathbb R^d\text{ and almost all~} (t,x) \in Q.
\end{equation} 
Given a right-hand side $f\in L^2(J,H^{-1}(\Omega))$ and some initial data $u_0\in L^2(\Omega)$,  we seek the solution $u\in X \coloneqq L^2(J,H^1_0(\Omega)) \cap H^1(J,H^{-1}(\Omega))$ to the parabolic problem
\begin{align}\label{eq:Heat}
\begin{aligned}
\partial_t u -\divergence ({\mathfrak a} \nabla u) &= f &&\text{in }Q,\\
u(0) &= u_0 &&\text{in }\Omega,\\
u & = 0 &&\text{on }J \times \partial \Omega.
\end{aligned}
\end{align}
The coefficient~$\mathfrak a$ might oscillate in time on a very fine scale~$\epsilon_{\mathfrak a}$, which needs to be resolved by a fine temporal discretization. 
Our approach groups the temporal discretization into coarse subintervals, on which we operate in parallel. We adopt ideas from the methodology known as localized orthogonal decomposition~\cite{MalP14,HenP13,MalP20} and apply them in Section~\ref{sec:timeParMethod} to the symmetric space-time variational formulation from \cite{SteW21}. That is, we construct an operator that takes coarse-scale functions for the time step and corrects them by orthogonal fine-scale projections onto the kernel of interpolation operators in time. These projections are, unlike typical LOD applications, local in time but generally global in space, without beneficial decay properties. The latter prevents spatial localization and thus makes precomputing basis functions impractical. Instead, we consider the local fine-scale correction step as an additional operator applied to the coarse-scale system. 
The solution to the resulting condensed problem agrees with the underlying fine-grid solution at coarse nodes and the fine-scale solution can be recovered in a post-processing step, see~\eqref{eq:FineSolutionReconstruction}.
The resulting operator equation introduced in Section~\ref{subsec:simplification} is solved using the MINRES scheme discussed in Section~\ref{subsec:minres}. 
Our variational derivation of the corrector problems allows us to characterize the norms governing the stability of the condensed problem, thereby identifying the associated Riesz lifts as natural preconditioners, see Section~\ref{subsec:RieszLift}. Uniform continuity and inf-sup bounds for the reduced problem then yield mesh-independent spectral bounds, which are preserved when the Riesz lifts are replaced by uniformly equivalent symmetric positive definite approximations as shown in Section~\ref{subsec:equivalentRieszMap}.
The construction of a robust preconditioner therefore reduces to finding computationally efficient realizations of operators whose required norm equivalences are specified by the variational analysis.
We design such preconditioners in Section~\ref{subsec:RieszRealization}. Numerical experiments in Section~\ref{sec:numExperiments} illustrate the performance of the resulting scheme.

\subsection*{Notation}
The notation $a \lesssim b$ for $a,b\in \mathbb R$ indicates the existence of a constant $0 < C < \infty$ that  does not depend on $a$, $b$, or any of the discretization parameters, such that $a\leq Cb$.  We write $a\eqsim b$ if $a \lesssim b$ and $b \lesssim a$. Moreover, for any space $G$ we denote its dual pairing by $\langle \xi,x \rangle \coloneqq \langle \xi,x \rangle_{G^*, G}$ for $\xi\in G^*$ and $x\in G$. Furthermore, we denote by $\langle \bigcdot ,\bigcdot\rangle_\Omega$ and $\langle \bigcdot ,\bigcdot\rangle_Q$ the inner product in $L^2(\Omega)$ and $L^2(Q)$, respectively.

\section{The time-parallel method}\label{sec:timeParMethod}
\label{sec:multiScale}
In this section, we derive our time-parallel method by exploiting the framework of the multiscale technique localized orthogonal decomposition (LOD) \cite{MalP20}, where a global coarse-scale solve is combined with a local fine-scale correction. 
The underlying variational formulation is from  \cite{SteW21}. We introduce this formulation in Section~\ref{subsec:VarFormSW}.
Thereafter, we discuss the fine-scale discretization in Section~\ref{subsec:FineScaleDiscret} and the orthogonal decomposition in Section~\ref{subsec:OrthoDecomp}.

\subsection{Variational formulation}\label{subsec:VarFormSW}
Let $V \coloneqq H^1_0(\Omega)$ with norm $\lVert \bigcdot \rVert_V\coloneqq\lVert\nabla \bigcdot \rVert_{L^2(\Omega)}$ and let $\mathcal{L}_{\rm is}(V,V^*)$ denote the space of bounded linear isomorphisms from $V$ to $V^*$. We set the Bochner spaces
\begin{align*}
X \coloneqq L^2(J,V) \cap H^1(J,V^*),\qquad
Y \coloneqq L^2(J,V),\qquad\text{and}\qquad
Z \coloneqq Y\times X.
\end{align*} 
We define for all $v \in V$ and almost all $t\in J$ the operator
\begin{align*}
A(t)v \coloneqq -\divergence ({\mathfrak a}(t) \nabla v) = \int_\Omega {\mathfrak a}(t) \nabla v \cdot \nabla \bigcdot \dx \in V^*.    
\end{align*}
Since the coefficient ${\mathfrak a}\in L^\infty(J,L^\infty(\Omega;\mathbb{R}^{d\times d}_\textup{sym}))$ is uniformly bounded from above and below, we have $A(t) \in \mathcal{L}_{\rm is}(V,V^*)$ for almost all $t\in J$.
Pointwise application of $A(t)$ in time defines a self-adjoint operator operator $A \in \mathcal{L}_{\rm is}(Y,Y^*)$.
We set with final-time trace $\gamma_{\mathfrak T}u\coloneqq u(\mathfrak T)\in L^2(\Omega)$ the inner products in $X$, $Y$, and $Z$ for all $u,v\in X$ and $\lambda,y\in Y$ as
\begin{align*}
\langle u,v\rangle_X & \coloneqq \langle u,v\rangle_Y+\langle \partial_tu,\partial_tv\rangle_{Y^*}+\langle\gamma_{\mathfrak T}u,\gamma_{\mathfrak T}v\rangle_\Omega,\\
\langle \lambda ,y \rangle_Y & \coloneqq  \langle A\, \lambda, y \rangle \coloneqq \int_{J}\langle A(t)\, \lambda, y\rangle \dt,\\
\langle (\lambda,u),(y,v)\rangle_Z & \coloneqq \langle \lambda,y\rangle_Y+\langle u,v\rangle_X.
\end{align*}
The induced norms are denoted by $\lVert u \rVert_X$, $\lVert\lambda \rVert_Y$, and $\lVert (\lambda,u)\rVert_Z$. Furthermore, the dual norm of $\lVert\bigcdot\rVert_Y$ reads for all $\xi \in Y^*$
\begin{align*}
    \lVert \xi \rVert_{Y^*}\coloneqq \sup_{\lambda \in Y\setminus \lbrace 0 \rbrace} \frac{ \xi(\lambda)}{\lVert \lambda \rVert_Y } = \lVert A^{-1} \xi \rVert_Y.
\end{align*}
We define the operators $\gamma_0 \in \cL(X,L^2(\Omega))$ and $B \in \cL(X,Y^*)$ by
\begin{align}
\label{eq:defGammaZeroB}
\begin{aligned}
\gamma_0 v \coloneqq v(0) \qquad\text{and}\qquad B v \coloneqq \partial_t v + A v \qquad\text{for all }v\in X.
\end{aligned}
\end{align}
It is well known that $(B,\gamma_0) \in \mathcal{L}_{\mathrm{is}}(X,Y^*\times L^2(\Omega))$, see, e.g.,~\cite[Thm.~6.6]{ErnG04} or \cite[Thm.~5.1]{SchS09}. 
The remainder of this subsection follows the derivation in~\cite{SteW21} of a variational formulation that is better suited to our approach, as it immediately allows for the inf-sup stability of the corrector problem, see Lemma~\ref{lem:wellPosedCorrector}.
We rewrite the variational problem in \eqref{eq:Heat} as the minimization problem 
\begin{align*}
u = \argmin_{v\in X}\, \lVert Bv - f\rVert_{Y^*}^2 + \lVert \gamma_0 v - u_0 \rVert^2_{L^2(\Omega)}.
\end{align*}
Following established arguments, see, e.g.,~\cite[Sec.~3.2]{MonSS24}, this minimization problem can equivalently be written as a saddle-point problem that seeks $(\eta,\chi,u) \in Y \times L^2(\Omega) \times X$ such that for all $y\in Y$, $\xi\in L^2(\Omega)$, and $v\in X$
\begin{align*}
\begin{aligned}
\langle \eta,y\rangle_Y+ \langle Bu,y\rangle +\langle \chi,\xi\rangle_\Omega + \langle \gamma_0u,\xi\rangle_\Omega & = \langle f,y\rangle + \langle u_0,\xi \rangle_\Omega,\\
\langle Bv,\eta\rangle + \langle \chi,\gamma_0 v\rangle_\Omega  & = 0.
\end{aligned}
\end{align*} 
In operator form, the system reads
\begin{align}\label{eq:Andreev}
\begin{pmatrix}
A & 0 & B \\
0 & \identity & \gamma_0 \\
B^\top  & \gamma_0^\top  &0 
\end{pmatrix}
\begin{pmatrix}
\eta\\
\chi\\
u
\end{pmatrix} = 
\begin{pmatrix}
f \\
u_0\\
0
\end{pmatrix}.
\end{align}
By inverting the operator $A$, we obtain $\eta = A^{-1}(f- Bu)$ and $\chi = u_0 - \gamma_0 u$.
Inserting these identities into the last equation of~\eqref{eq:Andreev} yields the Schur complement
\begin{align*}
B^\top A^{-1}(f- Bu) + \gamma_0^\top (u_0 - \gamma_0 u) = 0.
\end{align*}
In other words, $u\in X$ solves the equation
\begin{align}\label{eq:helperEq}
B^\top A^{-1}Bu + \gamma_0^\top \gamma_0 u = B^\top A^{-1} f + \gamma_0^\top u_0.
\end{align}
Exploiting the fact that $A^\top = A$, we obtain, using the definition of~$B$ in~\eqref{eq:defGammaZeroB}, that
\begin{align}\label{eq:Schur}
\begin{aligned}
B^\top A^{-1}Bu+ \gamma_0^\top \gamma_0 u & = (\partial_t^\top + A) (A^{-1}\partial_t u + u)+ \gamma_0^\top \gamma_0 u\\
& = \partial_t^\top A^{-1} \partial_t u + Au + \partial_t u + \partial_t^\top u + \gamma_0^\top \gamma_0 u.
\end{aligned}
\end{align}
Integration by parts shows that for all $v \in X$  
\begin{align*}
&\langle \partial_t u + \partial_t^\top u + \gamma_0^\top \gamma_0 u, v\rangle\\
& = \int_{J} \langle \partial_t u(t), v(t)\rangle\dt + \int_{J} \langle  \partial_t v(t),u(t)\rangle \dt + \langle \gamma_0 u,\gamma_0 v\rangle_\Omega = \langle \gamma_{\mathfrak T} u,\gamma_{\mathfrak T} v\rangle_\Omega.
\end{align*}
Hence, the last three terms on the right-hand side of~\eqref{eq:Schur} equal $\gamma_{\mathfrak T}^\top \gamma_{\mathfrak T}u$ and so equation~\eqref{eq:helperEq} leads to the equivalent problem
\begin{align}\label{eq:equivProblem}
 \partial_t^\top A^{-1} \partial_t u + Au + \gamma_{\mathfrak T}^\top \gamma_{\mathfrak T} u & = B^\top A^{-1} f + \gamma_0^\top u_0= f + \partial_t^\top A^{-1} f + \gamma_0^\top u_0.
\end{align}
We introduce the auxiliary variable $\lambda \coloneqq  - A^{-1} \partial_t u + A^{-1} f \in Y$ and substitute it in~\eqref{eq:equivProblem}. This leads to the equivalent problem: Seek $\lambda \in Y$ and $u\in X$ such that
\begin{align}\label{eq:S_Prob}
\begin{pmatrix}
A & \partial_t \\
\partial_t^\top & -(A+\gamma_{\mathfrak T}^\top \gamma_{\mathfrak T}) 
\end{pmatrix}
\begin{pmatrix}
\lambda\\ u
\end{pmatrix}
=  \begin{pmatrix}
 f \\ -(f+\gamma_0^\top u_0)
\end{pmatrix}.
\end{align}
The corresponding variational problem involves the bilinear form $s\colon Z\times Z \to \mathbb{R}$ defined for all $(\lambda,u),(y,v) \in Z$ as 
\begin{align*}
s(\lambda,u;y,v) &\coloneqq \int_J \langle {\mathfrak a}(t) \nabla_x \lambda,\nabla_x y\rangle_\Omega\dt + \int_{J} \langle \partial_t u(t),y(t)\rangle\dt \\
&\hphantom{\coloneqq} + \int_{J} \langle \partial_t v(t),\lambda(t)\rangle\dt - \int_{J} \langle {\mathfrak a}(t)\nabla_x u,\nabla_x v\rangle_\Omega \dt - \langle \gamma_{\mathfrak T} u,\gamma_{\mathfrak T}v\rangle_\Omega.
\end{align*}
The equivalent variational problem seeks $(\lambda,u)\in Z$ with 
\begin{align}\label{eq:VarProbStevWester}
s(\lambda,u;y,v) = \langle f,y-v\rangle  - \langle u_0,\gamma_0 v\rangle_\Omega \eqqcolon r(y,v)\qquad\text{for all }(y,v)\in Z.
\end{align}
 \begin{remark}[Identity $\lambda = u$]
Using~$\partial_t u + Au = f$ and the first line of~\eqref{eq:S_Prob} shows
 \begin{align*}
     \lambda = -A^{-1}\partial_t u + A^{-1}f = -A^{-1}\partial_t u + A^{-1}\partial_tu + A^{-1}Au = u.
 \end{align*}
 \end{remark}
The following proposition is shown in \cite[Thm.~3.3]{SteW21} and states the well-posedness of the variational problem~\eqref{eq:VarProbStevWester} with $Z_h \coloneqq Z$ and its discretization. Given a subspace $Y_h \subset Y$, it involves the discrete dual norm
\begin{align*}
\lVert\xi\rVert_{Y_h^*}\coloneqq\sup_{y_h\in Y_h\setminus\lbrace0\rbrace}\frac{\langle\xi,y_h\rangle}{\lVert y_h\rVert_Y}\qquad\text{for all }\xi\in Y_h^*.
\end{align*}
\begin{proposition}[Inf-sup condition]\label{prop:WellPosedness}
Let $Z_h \coloneqq Y_h \times X_h$ be a product space with closed conforming subspaces $Y_h \subset Y$ and $X_h \subset X$ such that
\begin{align}\label{eq:EquiHmin}
\lVert \partial_t v_h \rVert_{Y_h^*} \eqsim \lVert \partial_t v_h \rVert_{Y^*}\qquad\text{for all }v_h \in X_h.
\end{align}
Then one has with a uniformly bounded constant $M< \infty$ the continuity property
\begin{align*}
\sup_{(\lambda_h,u_h)\in Z_h\setminus \lbrace 0 \rbrace} \sup_{(y_h,v_h) \in Z_h \setminus \lbrace 0 \rbrace} \frac{s(\lambda_h,u_h;y_h,v_h)}{\lVert (\lambda_h,u_h)\rVert_{Z}\lVert (y_h,v_h)\rVert_{Z}}\leq M,
\end{align*}
the uniqueness property 
 \begin{align*}
\lbrace (y_h,v_h) \in Z_h\colon s(\lambda_h,u_h;y_h,v_h) = 0\text{ for all } (\lambda_h,u_h)\in Z_h\rbrace = \lbrace 0\rbrace,
\end{align*}
and, with a constant $\beta_h$ depending solely on the equivalence constants in \eqref{eq:EquiHmin}, 
\begin{align*}
0 < \beta_h \leq \inf_{(\lambda_h,u_h)\in Z_h\setminus \lbrace 0 \rbrace} \sup_{(y_h,v_h) \in Z_h \setminus \lbrace 0 \rbrace} \frac{s(\lambda_h,u_h;y_h,v_h)}{\lVert (\lambda_h,u_h)\rVert_{Z}\lVert (y_h,v_h)\rVert_{Z}}.
\end{align*}
\end{proposition}
Given a space $Z_h \subset Z$ satisfying \eqref{eq:EquiHmin} such as standard finite element discretizations on uniform or adaptively refined meshes \cite{DieST21,DieST26}, the continuity, uniqueness, and inf-sup condition in Proposition~\ref{prop:WellPosedness} yield the well-posedness of the discretized problem: For any $r \in Z^*$ there exists a unique $(\lambda_h,u_h)\in Z_h$ with
\begin{align}\label{eq:DiscrVarProb}
s(\lambda_h,u_h;y_h,v_h) = r(y_h,v_h)\qquad\text{for all }(y_h,v_h) \in Z_h. 
\end{align}
The solutions $(\lambda,u) \in Z$ to \eqref{eq:VarProbStevWester} and $(\lambda_h,u_h)\in Z_h$ to \eqref{eq:DiscrVarProb} satisfy
\begin{align}\label{eq:QuasiOpt}
\lVert \lambda - \lambda_h \rVert_Y^2 + \lVert u - u_h  \rVert_X^2 \lesssim \min_{(y_h,v_h)\in Z_h} \lVert \lambda - y_h \rVert_Y^2 + \lVert u - v_h  \rVert^2_X.
\end{align}
\subsection{Fine-scale discretization}\label{subsec:FineScaleDiscret}
Let $\tria_{h}$ denote a partition of the time interval $J = (0,\mathfrak T)$ with uniform time step size $h>0$.
Let $V_\delta \subset V$ be a discrete subspace and let $A_0\in \mathcal{L}_{\rm is}(V_\delta,V_\delta^*)$ be a self-adjoint positive definite reference operator that is spectrally equivalent to $A(t)$, meaning that there exist constants $0<c_0\leq C_0<\infty$ such that for all $v_\delta\in V_\delta$ and almost all $t\in J$
\begin{align}\label{eq:ReferenceOperatorEquivalence}
  c_0\langle A_0v_\delta,v_\delta\rangle \leq \langle A(t)v_\delta,v_\delta\rangle \leq C_0\langle A_0v_\delta,v_\delta\rangle.
\end{align}
For example, $A_0$ may be chosen as a scaled discrete Laplace operator or as a suitable preconditioner. We equip $V_\delta$ with the norm $\lVert \bigcdot\rVert_{V_\delta}^2 \coloneqq \langle A_0\, \bigcdot,\bigcdot \rangle$ and the corresponding dual norm $\lVert \bigcdot \rVert_{V_\delta^*}^2 = \langle \bigcdot, A_0^{-1}\bigcdot\rangle$. We assume that for all $v_\delta \in V_\delta$
\begin{align}\label{eq:EquiYstar}
\sup_{w_\delta\in V_\delta\setminus \lbrace 0 \rbrace}\frac{\langle v_\delta,w_\delta\rangle_{\Omega}}{\lVert w_\delta\rVert_{V_\delta}} \eqqcolon \lVert v_\delta\rVert_{V_\delta^*} \eqsim \lVert v_\delta\rVert_{V^*} \coloneqq \sup_{w\in V\setminus \lbrace 0 \rbrace} \frac{\langle v_\delta,w\rangle_{\Omega}}{\lVert w\rVert_{V}}. 
\end{align}
This property is well known for Lagrange finite elements on uniform and adaptively refined meshes \cite{DieST21,DieST26}. The boundedness of $\mathfrak a$ in \eqref{eq:CoeffUniformBound} yields
\begin{align}\label{eq:equisss}
c_{\mathfrak a}C_0^{-1}\lVert v_\delta \rVert_V^2\leq\lVert v_\delta \rVert_{V_{\delta}}^2\leq C_{\mathfrak a}c_0^{-1}\lVert v_\delta \rVert_V^2\qquad\text{ for all }v_\delta\in V_{\delta}.    
\end{align}
We define the discrete spaces 
\begin{align*}
S^1(\tria_{h}) & \coloneqq \lbrace \varphi \in H^1(J) \colon \varphi|_{T} \text{ is an affine polynomial for all } T \in \tria_{h}\rbrace,\\
\mathbb{P}_0(\tria_{h}) & \coloneqq \lbrace p \in L^2(J) \colon p|_{T} \text{ is a constant polynomial for all } T \in \tria_{h}\rbrace.
\end{align*}
Let $\nodes_{h}$ denote the nodes of $\tria_{h}$ and let $(\phi_j)_{j\in \nodes_{h}}$ denote the nodal basis of $S^1(\tria_{h})$. 
We set the tensor-product spaces 
\begin{align*}
X_h & \coloneqq S^1(\tria_{h}) \otimes V_{\delta} = \textup{span}\lbrace \phi_j v_{\delta} \colon j\in \nodes_{h}, v_{\delta} \in V_{\delta}\rbrace \subset X,\\
Y_h & \coloneqq \mathbb{P}_0(\tria_{{h}}) \otimes V_{\delta} = \textup{span}\lbrace \indicator_{T} v_{\delta} \colon T\in \tria_{h}, v_{\delta}\in V_{\delta}\rbrace \subset Y, \\
Z_h &\coloneqq Y_h \times X_h \subset Z.
\end{align*}
By definition, we have $\partial_t X_h \subset Y_h$, which verifies in combination with \eqref{eq:ReferenceOperatorEquivalence}--\eqref{eq:equisss} the assumption \eqref{eq:EquiHmin} of Proposition~\ref{prop:WellPosedness}, with constants depending only on $c_{\mathfrak a}$, $C_0$, and the lower constant in \eqref{eq:EquiYstar}. Consequently, \eqref{eq:DiscrVarProb} is well-posed and its unique solution $z_h = (\lambda_h,u_h)\in Z_h$ is quasi-optimal in the sense of \eqref{eq:QuasiOpt}.
\subsection{Orthogonal decomposition}\label{subsec:OrthoDecomp}
The application of the approach in \cite{SteW21} with many time steps results in large systems with high memory requirements. Therefore, we introduce a coarser partition $\tria_H$ of the time interval $J = (0,\mathfrak T)$ with uniform time step sizes $H > h$ such that $\tria_h$ is a refinement of $\tria_H$.
We define the discrete tensor-product spaces
\begin{align*}
X_H & \coloneqq S^1(\tria_{H}) \otimes V_{\delta} \subset X_h, \qquad 
Y_H  \coloneqq \mathbb{P}_0(\tria_{H}) \otimes V_{\delta} \subset Y_h,\qquad
Z_H  \coloneqq Y_H \times X_H.
\end{align*}
Consequently, the resulting discrete variational problem has a reduced memory requirement. However, this typically comes at the cost of reduced approximation properties, which is particularly severe if $\mathfrak a$ is oscillatory and needs to be resolved. Ideally, we would therefore like to preserve the macroscopic behavior of the fine-scale solution $z_h \in Z_h$ to \eqref{eq:DiscrVarProb} by an appropriate coarse-scale construction. 
To achieve this, we use ideas of~\cite{MalP20} and proceed as follows:
We define the nodal (in time) interpolation operator $\mathcal{I}_{H}\colon X_h \to X_H$ by
\begin{align*}
(\mathcal{I}_{H} v_h)(j) = v_h(j)\qquad\text{for all }v_h\in X_h \text{ and }j\in \nodes_{H}.
\end{align*}
Similarly, we define the (time) averaging operator $\Pi_{H}\colon Y_h \to Y_H$ with
\begin{align*}
(\Pi_{H} y_h)|_{T} \coloneqq \dashint_{T} y_h \ds \coloneqq \frac{1}{|T|} \int_{T} y_h \ds \qquad\text{for all }y_h\in Y_h\text{ and }T \in \tria_{H}.
\end{align*}
In other words, $\Pi_{H}$ denotes the $L^2$-orthogonal projection onto $Y_H$.
We set
\begin{align*}
    \mathcal J_H \coloneqq (\Pi_{H},{\mathcal I_{H}}) \colon Z_h\to Z_H.
\end{align*}
We define the correction operator $\mathcal{C}\colon Z_h \to Z_h^r \coloneqq Y_h^r \times X_h^r$ with $X_h^r \coloneqq \ker \mathcal{I}_{H} \subset X_h$ and $Y_h^r \coloneqq \ker \Pi_{H} \subset Y_h$ by
\begin{align}\label{eq:CorProb}
s(\mathcal{C} z_h,z^r_h) = s(z_h,z^r_h)\qquad\text{for all }z_h \in Z_h \text{ and }z_h^r \in Z_h^r.
\end{align}
The following lemma gives the well-definedness of the operator and its locality in time. For the latter, let $\support(y)_t \subset \overline J$ denote the support of a function $y\in Y$ restricted to the time interval $J = (0,\mathfrak T)$; that is,
\begin{align*}
\support(y)_t \coloneqq \lbrace t \in \overline J \colon (t,x) \in \support(y)\text{ for some } x\in \Omega \rbrace.
\end{align*}
\begin{lemma}[Local in time] \label{lem:wellPosedCorrector}
The operator~$\mathcal C$ defined in~\eqref{eq:CorProb} is well-defined and local in time; that is, $\mathcal C \in \mathcal L (Z_h,Z_h^r)$ is a bounded linear mapping and
\begin{align*}
\support(\mathcal{C}z_h)_t \subset \bigcup \lbrace T \in \tria_{H}\colon \operatorname{int}(T) \cap \support(z_h)_t \neq \emptyset \rbrace \qquad\text{for all } z_h \in Z_h. 
\end{align*}
\end{lemma}
\begin{proof}
Any $v_h^r \in X_h^r$ satisfies the integral mean property
\begin{align*}
\Pi_{H} \partial_t v_h^r = 0.
\end{align*}
This yields due to \eqref{eq:EquiHmin}, \eqref{eq:CoeffUniformBound}, and $\Pi_{H}$ being also the orthogonal projection in $L^2(J,V)$ for any $v_h^r \in X_h^r$ the equivalence
\begin{align}\label{eq:LocalInTimeNormEqui}
\begin{aligned}
&\lVert \partial_t v_h^r \rVert_{Y^*}  \eqsim \lVert \partial_t v_h^r \rVert_{Y^*_h} = \sup_{y_h\in Y_h\setminus \lbrace 0 \rbrace} \frac{\langle \partial_t v^r_h,y_h\rangle_Q}{\lVert y_h\rVert_Y}\\
&\qquad \eqsim \sup_{y_h\in Y_h\setminus \lbrace 0 \rbrace} \frac{\langle \partial_t v^r_h,  (1-\Pi_{H}) y_h \rangle_Q}{(\lVert \Pi_{H} y_h\rVert_Y^2 + \lVert (1-\Pi_{H}) y_h\rVert_Y^2)^{1/2}} = \lVert \partial_t v_h^r \rVert_{(Y_h^r)^*}.
\end{aligned}
\end{align}
Thus, Proposition~\ref{prop:WellPosedness} applies and yields well-posedness of the correction problem \eqref{eq:CorProb}. 
If $z_h \in Z_h$ satisfies $z_h|_T = 0$ for some $T \in \tria_H$, we replace $\mathcal{C} z_h$ on $T$ by zero. This modified correction is in $Z_h^r$ and satisfies \eqref{eq:CorProb}. As the solution to this corrector problem is unique, we obtain $\mathcal{C}z_h|_T = 0$. This shows locality.
\end{proof}

Our scheme now seeks $z_H^\textup{cor} = (\lambda_H^\textup{cor},u_H^\textup{cor}) \in Z_H^\textup{cor} \coloneqq (1-\mathcal{C}) Z_H$ with
\begin{align}\label{eq:LODProb}
s(z_H^\textup{cor},w_H^\textup{cor}) = r(w_H^\textup{cor})\qquad\text{for all }w_H^\textup{cor} \in Z_H^\textup{cor}.
\end{align}
Note that $(1-\mathcal C)Z_h=Z_H^\textup{cor}$: For $z_h\in Z_h$, we have $z_h-\mathcal J_Hz_h\in\ker\mathcal J_H=Z_h^r$, and $1-\mathcal C$ vanishes on $Z_h^r$, so that $(1-\mathcal C)z_h=(1-\mathcal C)\mathcal J_Hz_h\in Z_H^\textup{cor}$. The converse inclusion holds since $Z_H\subset Z_h$.
To verify the well-posedness of this problem, we observe that Proposition~\ref{prop:WellPosedness} and \eqref{eq:LocalInTimeNormEqui} yield the existence of a constant $\beta_{\rm r} > 0$ that is uniformly bounded away from zero with 
\begin{align*}
0< \beta_{\rm r} & \leq \inf_{z_h^r\in Z_h^r\setminus\lbrace0\rbrace} \sup_{w_h^r\in Z_h^r\setminus\lbrace0\rbrace} \frac{s(z_h^r,w_h^r)}{\lVert z_h^r\rVert_Z\lVert w_h^r\rVert_Z}.
\end{align*}

\begin{lemma}[Inf-sup stability of the corrected problem]\label{lem:infSupCorrProb}
 Recall the constants $0 < \beta_h  \leq M < \infty$ from Proposition~\ref{prop:WellPosedness}.
We have
\begin{align*}
0 < \frac{\beta_h\beta_{\rm r}}{M} \leq \inf_{z_H^{\rm cor}\in Z_H^{\rm cor}\setminus\lbrace 0 \rbrace} \sup_{w_H^{\rm cor}\in Z_H^{\rm cor}\setminus\lbrace 0\rbrace} \frac{s(z_H^{\rm cor},w_H^{\rm cor})}{\lVert z_H^{\rm cor}\rVert_Z \lVert w_H^{\textup{cor}}\rVert_Z}.
\end{align*}
\end{lemma}
\begin{proof}
The well-posedness of the corrector problem yields $\lVert\mathcal C \rVert_{\mathcal L(Z_h,Z_h)} \leq {M}/{\beta_{\rm r}}$.
As~$\mathcal{C}$ is a non-trivial projection, we obtain by the oblique projection
lemma \cite{Kat60}
\begin{align}\label{eq:IdMinusC-stability}
\lVert 1- \mathcal C\rVert_{\mathcal L(Z_h,Z_h)} = \lVert \mathcal C\rVert_{\mathcal L(Z_h,Z_h)} \leq {M}/{\beta_{\rm r}}.
\end{align}
The definition of the corrector problem in~\eqref{eq:CorProb} and the symmetry of $s(\bigcdot,\bigcdot)$ yield 
\begin{align*}
s(z_h^r,z_H^{\textup{cor}}) = s(z_H^{\textup{cor}} , z_h^r) = 0\qquad\text{for all }z_H^{\textup{cor}} \in Z_H^\textup{cor} \text{ and } z_h^r \in Z_h^r.
\end{align*} 
Consequently, the inf-sup condition on $Z_h$ and
\eqref{eq:IdMinusC-stability} imply for all $z_H^{\textup{cor}}\in Z_H^{\textup{cor}}$
\begin{align*}
&\beta_h\lVert z_H^{\textup{cor}}\rVert_Z
\leq \sup_{w_h\in Z_h\setminus\lbrace0\rbrace} \frac{s(z_H^{\textup{cor}},w_h)} {\lVert w_h\rVert_Z} = \sup_{w_h\in Z_h\setminus\lbrace0\rbrace} \frac{s(z_H^{\textup{cor}},(1-\mathcal C)w_h)}{\lVert w_h\rVert_Z}\\
&\leq \lVert 1-\mathcal C \rVert_{\mathcal L(Z_h,Z_h)} \sup_{w_H^{\textup{cor}}\in Z_H^{\textup{cor}}\setminus\lbrace0\rbrace}\frac{s(z_H^{\textup{cor}},w_H^{\textup{cor}})}{\lVert w_H^{\textup{cor}}\rVert_Z}\leq \frac{M}{\beta_{\rm r}}\sup_{w_H^{\textup{cor}}\in Z_H^{\textup{cor}}\setminus\lbrace0\rbrace}\frac{s(z_H^{\textup{cor}},w_H^{\textup{cor}})}{\lVert w_H^{\textup{cor}}\rVert_Z}.
\end{align*}
Taking the infimum over all $z_H^{\textup{cor}}\in Z_H^{\textup{cor}}\setminus\lbrace0\rbrace$ concludes the proof.
\end{proof}
The following lemma shows that the solution to~\eqref{eq:LODProb} captures the coarse-scale behavior of the fine-scale solution $z_h \in Z_h$ to~\eqref{eq:DiscrVarProb}. More precisely, it yields a function~$z_H^\mathrm{cor}$ with the property~$\mathcal J_H z_H^\mathrm{cor} = \mathcal J_H z_h$ without solving the global fine-scale problem. This is the desired property of the scheme. 
\begin{lemma}[Matching interpolation]\label{lem:MatchingInterpolation}
The solutions $(\lambda_h,u_h) \in Z_h$ to the fine-scale problem \eqref{eq:DiscrVarProb} and $(\lambda_H^\textup{cor},u_H^\textup{cor}) \in Z_H^\textup{cor}$ to the corrected problem \eqref{eq:LODProb} satisfy
\begin{align*}
\mathcal{I}_{H} u_H^\textup{cor} = \mathcal{I}_{H} u_h\qquad\text{and}\qquad \Pi_{H} \lambda_H^\textup{cor} = \Pi_{H} \lambda_h.
\end{align*}
\end{lemma}
\begin{proof}
The solution $z_h \in Z_h$ to  \eqref{eq:DiscrVarProb} decomposes into 
\begin{align*}
z_h = z_h^r + \tilde z_H^\textup{cor}\qquad\text{with }z_h^r \coloneqq \mathcal{C} z_h \in Z_h^r\text{ and }\tilde z_H^\textup{cor} \coloneqq (1-\mathcal{C}) z_h \in Z_H^\textup{cor}.
\end{align*}
Since by design the spaces $Z_h^r$ and $ Z_H^\textup{cor}$ are orthogonal with respect to $s(\bigcdot,\bigcdot)$, the solution $z_h$ satisfies for all $w_H^\textup{cor} \in Z_H^\textup{cor}$
\begin{align*}
r(w_H^\textup{cor}) &= 
s(z_h,w_H^\textup{cor}) = s(z_h^r + \tilde z_H^\textup{cor},w_H^\textup{cor})\\
&=  s(w_H^\textup{cor},z_h^r)  +  s(\tilde z_H^\textup{cor},w_H^\textup{cor}) =  s(\tilde z_H^\textup{cor},w_H^\textup{cor}) .
\end{align*} 
Hence, $\tilde z_H^\textup{cor} = z_H^\textup{cor}$ is the unique solution to \eqref{eq:LODProb}, leading to
\begin{align*}
&(\Pi_{H},\mathcal{I}_{H}) z_h = (\Pi_{H},\mathcal{I}_{H}) (z_h^r + z_H^\textup{cor}) =  (\Pi_{H},\mathcal{I}_{H}) z_H^\textup{cor}.\qedhere
\end{align*}
\end{proof}

\subsection{Connections to multiscale methods}
The above construction is a classical approach in the context of multiscale problems, where $\mathfrak a$ in~\eqref{eq:Heat} is characterized by strong oscillations possibly in space and time.
Originally developed for elliptic problems \cite{MalP20}, the LOD method was extended to a space-time formulation in~\cite{LjuMM22}. Other related multiscale techniques in the space-time setting are presented in~\cite{SchS22,MatSS23} or~\cite{ChuELW18,ChuHW25}. We also mention the approach in~\cite{OwhZ08}, where fine oscillations are treated by appropriate coordinate transformations. The main idea of such approaches is a change of basis on a coarse level, which suitably incorporates information about the operator. However, this requires explicitly computing the adapted basis. 

This is an important difference from our approach. While the fundamental ideas of the LOD methodology~\cite{MalP20} are employed for the space-time formulation in~\cite{SteW21}, we do not aim to construct a basis, which would classically consist of the corrected basis functions $((1-\mathcal C)\phi_j)_j$, where $(\phi_j)_j$ forms a basis of $Z_H$. Although being local in time (see Lemma~\ref{lem:wellPosedCorrector}), they are generally globally supported in space. 
Hence, explicitly assembling and storing the corrected basis functions would be computationally expensive. We avoid this difficulty by applying the correction operator only to the current Krylov vector within an iterative solver. This is discussed in the following section. In particular, the parallel-in-time structure can be exploited well in such a setting. Note that the idea of achieving parallelism in time by appropriate multiscale constructions has also been considered in~\cite{Bot02} for ODE systems.

\section{Matrix-free iterative solver}\label{sec:MatrixFree}

In this section, we present a matrix-free MINRES solver that makes use of the general construction in~\eqref{eq:LODProb}.
Let $E_{H,h}\colon Z_H\to Z_h$ denote the canonical prolongation and define
\begin{align*}
P_H^\textup{cor}\coloneqq(1-\mathcal C)E_{H,h} \colon Z_H\to Z_H^\textup{cor}\subset Z_h.
\end{align*}
Furthermore, we set the operator~$S_h\colon Z_h \to Z_h^*$ with $z_h \mapsto s(z_h,\bigcdot)$ and
\begin{align*}
F_h \coloneqq \begin{pmatrix}
f\\
-f- \gamma_0^\top u_0
\end{pmatrix} \in Z_h^*.
\end{align*}
Then \eqref{eq:LODProb} is equivalent to the problem of seeking $(\lambda_H,u_H) \in Z_H$ with 
\begin{align}\label{eq:OperatorEq1}
(P_H^\textup{cor})^\top S_h P_H^\textup{cor}  
\begin{pmatrix}
\lambda_H \\ 
u_H
\end{pmatrix} = (P_H^\textup{cor} )^\top F_h.
 \end{align}

\subsection{Simplification}\label{subsec:simplification}
A direct application of MINRES to \eqref{eq:OperatorEq1} would require a costly computation of the adjoint corrector $(P_H^\textup{cor})^\top$. This subsection shows that this evaluation can be circumvented.
\begin{lemma}[Reduced operator]\label{lem:RedOperator}
It holds that
\begin{equation}
   E_{H,h}^\top S_h P_H^\textup{cor} = (P_H^\textup{cor})^\top S_h P_H^\textup{cor}.\notag
\end{equation}
\end{lemma}
\begin{proof}
By the definition in \eqref{eq:CorProb}, we have for all $u_H,v_H \in Z_H$ the identity
    \begin{align*}
        \langle  E_{H,h}^\top \mathcal C^\top S_h P_H^\textup{cor} u_H, v_H\rangle = s(P_H^\textup{cor} u_H ,\mathcal C E_{H,h} v_H) = 0.
    \end{align*}
    This shows $E_{H,h}^\top \mathcal C^\top S_h P_H^\textup{cor}= 0$ and concludes the proof.
\end{proof}
Let $p_h^{\rm r}\in Z_h^r$ solve
\begin{align}\label{eq:def_Pr}
  s(p_h^{\rm r},z_h^r) = \langle F_h, z_h^r\rangle   \qquad\text{for all } z_h^r\in Z_h^r.
\end{align}
We use this function to avoid the computationally expensive mapping $\mathcal{C}^\top$ in the definition of the right-hand side $(P_H^\textup{cor})^\top F_h$ of~\eqref{eq:OperatorEq1}, as shown in the following lemma.
\begin{lemma}[Kernel solve]\label{lem:rhs-compression}
The function $p_h^{\rm r}\in Z_h^r$ defined in \eqref{eq:def_Pr} satisfies 
\begin{equation*}
(P_H^\textup{cor})^{\top}F_h = E_{H,h}^\top (F_h - S_h p_h^{\rm r}).    
\end{equation*}
\end{lemma}
\begin{proof}
Let $\xi_H\in Z_H$ and let $p_h^{\rm r}\in Z_h^r$ be as defined in~\eqref{eq:def_Pr}. The definition of $\mathcal C$ and the symmetry of $s(\bigcdot,\bigcdot)$ yield
\begin{align*}
  \langle F_h,\mathcal CE_{H,h}\xi_H\rangle = s(p_h^{\rm r},\mathcal CE_{H,h}\xi_H) = s(p_h^{\rm r},\xi_H) = \langle S_h p_h^{\rm r},E_{H,h}\xi_H\rangle.
\end{align*}
Therefore, we obtain
\begin{align*}
  \langle (P_H^\textup{cor})^{\top}F_h, \xi_H\rangle = \langle F_h,P_H^\textup{cor} \xi_H\rangle = \langle F_h,\xi_H\rangle - \langle S_h p_h^{\rm r}, E_{H,h}\xi_H\rangle.
\end{align*}
This concludes the proof.
\end{proof}
Lemmas~\ref{lem:RedOperator} and~\ref{lem:rhs-compression} show that the operator and right-hand side in \eqref{eq:OperatorEq1} equal
\begin{align*}
    A_H & \coloneqq  E_{H,h}^\top S_h P_H^\textup{cor} = (P_H^\textup{cor})^\top S_h P_H^\textup{cor} \colon Z_H \to Z_H^*,\\
    b_H & \coloneqq E_{H,h}^\top( F_h - S_h p_h^{\rm r}) = (P_H^\textup{cor})^{\top}F_h\in Z_H^*.
\end{align*}
Computing $b_H$ and evaluating $A_Hz_H$ only involve solves in $Z_h^\mathrm{r}$.
Functions in $X_h^\mathrm{r}$ vanish at the coarse nodes, and the zero-mean constraint on $Y_h^\mathrm{r}$ acts separately on each coarse interval. By locality of $s$, the slab problems can thus be solved in parallel with respect to the coarse temporal partition, see Algorithm~\ref{alg:minres_op} below.
Since $z_h$ solves \eqref{eq:DiscrVarProb} with right-hand side $F_h$, \eqref{eq:CorProb} and \eqref{eq:def_Pr} give $\mathcal Cz_h=p_h^{\rm r}$.
With Lemma~\ref{lem:MatchingInterpolation}, the fine-scale solution can be expressed using the solution~$z_H$ of~\eqref{eq:OperatorEq1} and~$p_h^{\rm r}$ as
\begin{align}\label{eq:FineSolutionReconstruction}
  z_h=P_H^\textup{cor}z_H+p_h^{\rm r}.
\end{align}
Since $p_h^{\rm r}$ is computed once in line~1 of Algorithm~\ref{alg:minres_op}, this requires only one additional local solve per coarse time interval.
\begin{remark}[Relation to static condensation]\label{rem:StaticCondensation}
The reduction of the fine-scale problem \eqref{eq:DiscrVarProb} to the coarse-scale problem \eqref{eq:OperatorEq1} can equivalently be interpreted as static condensation in time. Indeed, with respect to the direct sum decomposition $Z_h = E_{H,h} Z_H \oplus Z_h^r$, the operator $A_H$ is the Schur complement of $S_h$ obtained by eliminating the degrees of freedom associated with $Z_h^r$, and $b_H$ is the corresponding  condensed right-hand side. The remaining degrees of freedom correspond to the values of $u_h$ at the coarse temporal nodes and the integral means of $\lambda_h$ over the coarse time intervals.
The benefit of the derivation via orthogonal decompositions lies in the stability analysis and the construction of a suitable preconditioner. 
In particular, Lemma~\ref{lem:infSupCorrProb} transfers the uniform inf-sup stability of the fine-scale problem to the corrected problem and thus identifies $\|P_H^{\mathrm{cor}}\,\bigcdot\,\|_Z$ as a suitable norm on $Z_H$.
Its uniform equivalence to a quotient norm, established in Section~\ref{subsec:RieszLift} below, provides the basis for the construction of an efficient preconditioner for the Schur complement.
\end{remark}
\subsection{MINRES realization}\label{subsec:minres}
This subsection illustrates the application of the MINRES scheme, as discussed in \cite{GunHS14}, to the operator equation $A_Hz_H=b_H$ with the self-adjoint operator $A_H\colon Z_H \to Z_H^*$ and right-hand side $b_H \in Z_H^*$. 
We implement the iteration without explicitly forming $A_H$ or $P_H^\textup{cor}$. Instead, the action of $A_H$ is evaluated for any $q_H\in Z_H$ by first computing $\kappa_h^r = \mathcal{C}E_{H,h}q_H\in Z_h^r$ from 
\begin{align}\label{eq:MinresCorrector}
s(\kappa_h^r,z_h^r) = s(E_{H,h}q_H,z_h^r) \qquad\text{for all }z_h^r\in Z_h^r.
\end{align}
Subsequently, we compute $A_Hq_H$ by the identity
\begin{align}\label{eq:MinresOperatorEvaluation}
A_Hq_H = E_{H,h}^\top S_h(E_{H,h}q_H-\kappa_h^r) \in Z_H^*.
\end{align}
The solve in \eqref{eq:MinresCorrector} decomposes into independent problems on the coarse time slabs. The resulting MINRES iteration involves the Riesz map $R_H\colon Z_H\to Z_H^*$ defined with an inner product  $\langle\bigcdot,\bigcdot\rangle_{Z_H}$ on $Z_H=Y_H\times X_H$ by
\begin{align}\label{eq:DefRH}
\langle R_Hv_H,w_H\rangle = \langle v_H,w_H\rangle_{Z_H} \qquad\text{for all }v_H,w_H\in Z_H.
\end{align}
The routine is displayed in Algorithm~\ref{alg:minres_op}, see also~\cite[Alg.~3.1]{GunHS14}. The $k$-th iterate and the corresponding residual are denoted by 
\begin{align*}
   z_H^{(k)} \in Z_H\qquad \text{and}\qquad   r_H^{(k)} \coloneqq b_H-A_Hz_H^{(k)}\in Z_H^*.
\end{align*}
Let $\lVert\bigcdot\rVert_{Z_H}$ denote the norm induced by $\langle\bigcdot,\bigcdot\rangle_{Z_H}$ and set the corresponding dual norm 
\begin{align*}
    \lVert z_H^*\rVert_{R_H^{-1}} &\coloneqq \langle  z_H^*,R_H^{-1} z_H^*\rangle^{1/2} = \sup_{z_H \in Z_H\setminus \lbrace 0 \rbrace} \frac{\langle z_H^*,z_H\rangle}{\lVert z_H \rVert_{Z_H}} \qquad\text{for all }z_H^* \in Z_H^*.
\end{align*}
\begin{algorithm}
\caption{Matrix-free MINRES for \eqref{eq:OperatorEq1}}
\label{alg:minres_op}
\begin{algorithmic}[1]
  \Require $E_{H,h}\colon Z_H\to Z_h$, $S_h\colon Z_h\to Z_h^*$,
  $F_h\in Z_h^*$, and Riesz map $R_H\colon Z_H\to Z_H^*$
  \State Compute $p_h^{\rm r}\in Z_h^r$ with \eqref{eq:def_Pr}  \Comment{in parallel}
  \State Set $b_H\coloneqq E_{H,h}^\top(F_h-S_hp_h^{\rm r}) \in Z_H^*$
  \State Set $z_H^{(0)}\coloneqq 0$, $v_0\coloneqq 0 \in Z_H^*$,  $v_1\coloneqq b_H$, and 
  $w_0\coloneqq w_1\coloneqq 0 \in Z_H$
  \State Compute $q_1\coloneqq R_H^{-1}v_1 \in Z_H$ \Comment{Riesz lift}
  \State Set ${\varepsilon_0} \coloneqq \gamma_1\coloneqq\langle v_1,q_1\rangle^{1/2}$, $s_0\coloneqq s_1\coloneqq 0$, and
  $c_0\coloneqq c_1\coloneqq1$
  \State Set $v_1\coloneqq \gamma_1^{-1}v_1 \in Z_H^*$ and
  $q_1\coloneqq\gamma_1^{-1} q_1 \in Z_H$
  \For{$k=1,2,\dots$ until convergence}
    \State Compute $\kappa_k^r \coloneqq \mathcal{C} E_{H,h} q_k \in Z_h^r$ \Comment{in parallel}
    \State Set  $a_k \coloneqq E_{H,h}^\top S_h(E_{H,h}q_k-\kappa_k^r) =A_Hq_k \in Z_H^*$, see \eqref{eq:MinresOperatorEvaluation}
    \State Set $\delta_k\coloneqq\langle a_k,q_k\rangle$ and  $v_{k+1}\coloneqq a_k-\delta_kv_k-\gamma_kv_{k-1} \in Z_H^*$
    \State Compute $q_{k+1}\coloneqq R_H^{-1}v_{k+1}$  \Comment{Riesz lift}
    \State Set $\gamma_{k+1}\coloneqq \langle v_{k+1},q_{k+1}\rangle^{1/2}$, $v_{k+1}\coloneqq \gamma_{k+1}^{-1} v_{k+1}$, and $q_{k+1}\coloneqq \gamma_{k+1}^{-1} q_{k+1}$
	\State Set $\alpha_0 \coloneqq c_k\delta_k-c_{k-1}s_k\gamma_k$
    \State Set
    $\alpha_1\coloneqq (\alpha_0^2+\gamma_{k+1}^2)^{1/2}$,
    $\alpha_2\coloneqq s_k\delta_k+c_{k-1}c_k\gamma_k$, and
    $\alpha_3\coloneqq s_{k-1}\gamma_k$
    \State Set 
    $c_{k+1}\coloneqq\alpha_0/\alpha_1$ and
    $s_{k+1}\coloneqq\gamma_{k+1}/\alpha_1$
    \State Set $w_{k+1} \coloneqq \alpha_1^{-1}(q_k-\alpha_3w_{k-1}-\alpha_2w_k)$ and $z_H^{(k)} \coloneqq z_H^{(k-1)} +c_{k+1}{\varepsilon_{k-1}}w_{k+1}$
    \State Set ${\varepsilon_k}\coloneqq-s_{k+1}{\varepsilon_{k-1}}$
  \EndFor
  \State \Return $z_H^{(k)}$
\end{algorithmic}
\end{algorithm}%
\begin{proposition}[Convergence]\label{prop:minres-convergence}
Suppose there are constants $0<c_R\leq C_R<\infty$ with
\begin{align}\label{eq:RieszNormEquivalence}
c_R\lVert z_H\rVert_{Z_H} \leq \lVert P_H^\textup{cor}z_H\rVert_Z \leq C_R\lVert z_H\rVert_{Z_H} \qquad\text{for all }z_H\in Z_H.
\end{align}
Then  the condition number $\kappa_H \coloneqq \lVert T_H\rVert\,\lVert T_H^{-1}\rVert$ of $T_H\coloneqq R_H^{-1}A_H\colon Z_H\to Z_H$, with operator norms induced by $\lVert\bigcdot\rVert_{Z_H}$, satisfies $1\leq\kappa_H \leq C_R^2 c_R^{-2}M^2\beta^{-1}_h\beta^{-1}_{\rm r}$ and the residuals satisfy 
\begin{align*}
\lVert r_H^{(k)}\rVert_{R_H^{-1}} &\leq 2 \left(\frac{\kappa_H-1}{\kappa_H+1} \right)^{\lfloor k/2\rfloor} \lVert r_H^{(0)}\rVert_{R_H^{-1}}.
\end{align*}
\end{proposition}
\begin{proof}
 The operator $T_H$ is self-adjoint and invertible with respect to $\langle \bigcdot ,\bigcdot\rangle_{Z_H}$. With $\widetilde{M}\coloneqq\lVert T_H\rVert$, $\widetilde{\beta}\coloneqq\lVert T_H^{-1}\rVert^{-1}$, and $\kappa_H=\widetilde{M}/\widetilde{\beta}$, its spectrum satisfies, according to \eqref{eq:RieszNormEquivalence} and Lemma~\ref{lem:infSupCorrProb},
\begin{align*}
\sigma(T_H) \subset [-\widetilde{M},-\widetilde{\beta}]\cup[\widetilde{\beta},\widetilde{M}]\quad\text{with}\quad \widetilde{M} \leq M C_R^2\quad\text{and}\quad
c_R^2 {\beta_h\beta_{\rm r}}/{M} \leq \widetilde{\beta}.
\end{align*}
Classical MINRES convergence theory applies, see, e.g.,~\cite[Thm.~4.14]{ElmSW14}, and yields the statement.
\end{proof}

\subsection{Riesz lift for the corrected problem}\label{subsec:RieszLift}
\leavevmode
In order to obtain a uniform convergence rate in Proposition~\ref{prop:minres-convergence}, we need a Riesz lift with respect to a norm that satisfies~\eqref{eq:RieszNormEquivalence} independently of the $h$, $H$, and $\delta$. 
For this, we consider the quotient norm associated with the projection $\mathcal J_H = (\Pi_{H},{\mathcal I_{H}}) \colon Z_h\to Z_H$, i.e.,
\begin{align}\label{eq:QuotientNorm}
 \lVert z_H\rVert_{Z_H,\mathrm q} \coloneqq \inf_{\substack{z_h\in Z_h\\\mathcal J_Hz_h=z_H}} \lVert z_h\rVert_Z = \inf_{z_h^r\in Z_h^r}\lVert z_H+z_h^r\rVert_Z \qquad\text{for all }z_H\in Z_H.
\end{align}
The following lemma shows that this norm satisfies~\eqref{eq:RieszNormEquivalence}. 
\begin{lemma}[Quotient and corrected norms]\label{lem:QuotientCorrectedEquivalence}
For all $z_H\in Z_H$, one has
\begin{align}
  \lVert z_H\rVert_{Z_H,\mathrm q} \leq \lVert P_H^\textup{cor}z_H\rVert_Z \leq \lVert 1-\mathcal C\rVert_{{\mathcal L}(Z_h,Z_h)} \lVert z_H\rVert_{Z_H,\mathrm q}.\notag
\end{align}
\end{lemma}
\begin{proof}
Since by definition $\mathcal J_H\mathcal C=0$, we have
\begin{align*}
  {\mathcal J_HP_H^\textup{cor}z_H = \mathcal J_H(1-\mathcal C)E_{H,h} z_H = \mathcal J_H E_{H,h} z_H = z_H \qquad\text{for all }z_H \in Z_H.}
\end{align*}
Hence, $P_H^\textup{cor}z_H$ is an admissible function in the minimization problem \eqref{eq:QuotientNorm}, which proves the first
inequality. Conversely, any $z_h\in Z_h$ with $\mathcal J_Hz_h=z_H$ satisfies
\begin{align*}
  z_h- z_H\in\ker\mathcal J_H=Z_h^r.
\end{align*}
Since $1-\mathcal C$ vanishes on $Z_h^r$, we have the identity $P_H^\textup{cor}z_H = (1-\mathcal C)E_{H,h} z_H = (1-\mathcal C)z_h$.
Consequently, we obtain the bound
\begin{align*}
  \lVert P_H^\textup{cor}z_H\rVert_Z \leq \lVert 1-\mathcal C\rVert_{{\mathcal L}(Z_h,Z_h)} \lVert z_h\rVert_Z.
\end{align*}
Taking the infimum over all admissible $z_h$ proves the assertion.
\end{proof}
The infimum in \eqref{eq:QuotientNorm} is attained by a unique minimizer. That is, there exists a well-defined linear operator $\mathcal L_H\colon Z_H\to Z_h$ with
\begin{align*}
\mathcal{L}_H z_H\coloneqq \argmin_{\substack{z_h\in Z_h\\\mathcal J_Hz_h=z_H}} \lVert z_h\rVert_Z\qquad\text{for all }z_H \in Z_H.
\end{align*}
The operator defines the inner product inducing the quotient norm, namely
\begin{align}
  \langle z_H,w_H\rangle_{Z_H,\mathrm q} \coloneqq \langle\mathcal L_Hz_H,\mathcal L_Hw_H\rangle_Z\qquad\text{for all }z_H,w_H\in Z_H.\notag
\end{align}
The corresponding Riesz map $R_{H,\mathrm q}\colon Z_H\to Z_H^*$ yields by Proposition~\ref{prop:minres-convergence} and Lemma~\ref{lem:QuotientCorrectedEquivalence}  {a uniform convergence rate of the MINRES scheme.} However, the direct realization of~$R_{H,\mathrm q}$ is very costly.  %
The following subsection therefore replaces the time-dependent operator $A(t)$ by %
the time-independent reference operator $A_0$ from \eqref{eq:ReferenceOperatorEquivalence}, resulting in an equivalent quotient norm with a closed form.
\subsection{Equivalent Riesz map}\label{subsec:equivalentRieszMap}
Recall the operator $A_0$ with \eqref{eq:ReferenceOperatorEquivalence} and the norms $\lVert\bigcdot\rVert_{V_{\delta}}$ and $\lVert\bigcdot\rVert_{V_{\delta}^*}$ from Section~\ref{subsec:FineScaleDiscret}.
We set for $v_h\in L^2(J,V_{\delta})$ and $\xi \in Y_h^*$ the norms
\begin{align*}
\lVert v_h \rVert_{Y_0}^2 \coloneqq \int_J \langle A_0 v_h,v_h\rangle \dt \qquad\text{and}\qquad \lVert \xi \rVert_{Y_0^*} \coloneqq \sup_{w_h \in Y_h\setminus\lbrace0\rbrace} \frac{\langle \xi,w_h\rangle}{\lVert w_h \rVert_{Y_0}}.
\end{align*}
These norms are uniformly equivalent to $\lVert \bigcdot \rVert_Y$ in $Y_h$ and $\lVert \bigcdot \rVert_{Y_h^*}$ in $Y_h^*$, respectively, due to \eqref{eq:ReferenceOperatorEquivalence}.
We set the norms \begin{align}\label{eq:ReferenceNormsXZ}
\begin{aligned}
\lvert u_h \rvert_{X_0}^2 & \coloneqq \lVert u_h \rVert_{Y_0}^2 + \lVert \partial_t u_h \rVert_{Y_0^*}^2&& \text{ for all }u_h\in X_h,\\
\lVert u_h\rVert_{X_0}^2 & \coloneqq \lvert u_h\rvert_{X_0}^2+\lVert\gamma_{\mathfrak T}u_h\rVert_{L^2(\Omega)}^2 && \text{ for all }u_h\in X_h,\\
\lVert (\lambda_h,v_h) \rVert_{Z_0}^2 & \coloneqq \lVert \lambda_h\rVert_{Y_0}^2 + \lVert v_h \rVert_{X_0}^2 && \text{ for all }(\lambda_h,v_h)\in Z_h.
\end{aligned}
\end{align}
Replacing $A$ with $A_0$ in the quotient norm leads due to \eqref{eq:EquiHmin} and Lemma~\ref{lem:QuotientCorrectedEquivalence} to
\begin{align}\label{eq:ReferenceQuotientEquivalence}
 \inf_{\substack{z_h\in Z_h\\\mathcal J_Hz_h=z_H}} \lVert z_h\rVert_{Z_0} \eqqcolon \lVert z_H\rVert_{Z_H,\mathrm q,0} \eqsim \lVert z_H\rVert_{Z_H,\mathrm q} \eqsim \lVert P_H^\textup{cor}z_H\rVert_Z.
\end{align}
Let $0=t_0<t_1<\dots<t_N=\mathfrak T$ denote the nodes of $\tria_{H}$.
Moreover, let $X_h|_{T_j}\coloneqq S^1(\tria_{h})|_{T_j}\otimes V_{\delta}$ denote the restrictions of functions in $X_h$ to $T_j\coloneqq [t_{j-1},t_j] \in \tria_{H}$. We define for all $a,b\in V_{\delta}$ the energy
\begin{align}\label{eq:SlabEnergy}
  \mathfrak e_{T_j}(a,b)& \coloneqq \inf_{\substack{v_h\in  %
X_h|_{T_j}\\ v_h(t_{j-1})=a,\;v_h(t_j)=b}} \int_{T_j} \left(\langle A_0v_h,v_h\rangle + \langle \partial_tv_h,A_0^{-1}\partial_t v_h\rangle \right)\dt{%
.}
\end{align}
The following lemma expresses the local energies~$\mathfrak e_{T_j}$ in closed form by functions of the $L^2(\Omega)$-realization $\mathscr A_0\colon V_{\delta}\to V_{\delta}$ of $A_0$, i.e.,
\begin{align*}
  \langle \mathscr A_0 v_\delta ,w_\delta \rangle_{\Omega} =  \langle A_0v_\delta ,w_\delta \rangle \qquad\text{for all }v_\delta ,w_\delta \in V_{\delta}.
\end{align*}
Since $\mathscr A_0$ is self-adjoint with respect to the $L^2(\Omega)$ inner product, functions of $\mathscr A_0$ are defined through the standard spectral calculus.
Let $m \in \mathbb N$ denote the number of fine time steps per coarse time step; that is, 
\begin{align*}
m = H/h = \#\lbrace T \in \tria_h \colon T \subset T_j\rbrace\qquad\text{for any }T_j\in \tria_H.    
\end{align*}
Moreover, we define for all $\nu>0$ the functions
\begin{align}
  \varrho(\nu)&\coloneqq\Bigl(1+\frac{\nu^2}{12}\Bigr)^{1/2},\qquad
  \zeta(\nu)\coloneqq\frac{1-\nu^2/6}{1+\nu^2/3+\nu\varrho(\nu)},\label{eq:DefZeta}\\
\vartheta_\pm(\nu)&\coloneqq\varrho(\nu)\,\frac{1\mp\zeta(\nu)^m}{1\pm\zeta(\nu)^m},\qquad
\Theta_\pm\coloneqq\vartheta_\pm(h\mathscr A_0).\label{eq:DefVartheta}
\end{align}
\begin{lemma}[Exact energy]\label{lem:ExactEnergy}
We have for any coarse time interval $T_j = [t_{j-1},t_j]\in \tria_{H}$ and endpoints $a,b\in V_{\delta}$ the identity
\begin{align*}
  \mathfrak e_{T_j}(a,b) &=  \frac12 \langle{%
\Theta_+}(a+b),
    a+b \rangle_\Omega
  + \frac12 \langle{%
\Theta_-}(b-a),b-a\rangle_\Omega .
\end{align*}
\end{lemma}

\begin{proof}
A simple separation of the cases~$\nu^2 \leq 6$ and~$\nu^2 > 6$ yields~$|\zeta(\nu)|<1$, which implies~$1 \pm \zeta(\nu)^m >0$. Thus, the denominator and numerator in the definition of~$\vartheta_\pm(\nu)$ are positive. Hence,~$\vartheta_\pm(\nu)$ is well-defined and positive for all $\nu > 0$. 
This yields that~$\Theta_\pm$ is well-defined, self-adjoint, and positive definite.
Let $(\varphi_\ell)_{\ell=1}^{N_\delta}$ with $N_\delta \coloneqq \dim V_\delta$ denote an $L^2(\Omega)$-orthonormal basis  of $V_{\delta}$  with eigenvalues $\mu_\ell>0$ in the sense that 
\begin{align}\label{eq:EV_A}
  \mathscr A_0\varphi_\ell=\mu_\ell\varphi_\ell.
\end{align}
Let $a,b\in V_\delta$ and let $v_h \in  X_h$. We decompose these functions into
\begin{align*}  
  a =\sum_{\ell=1}^{N_\delta}a_\ell\varphi_\ell,
  \quad b =\sum_{\ell=1}^{N_\delta}b_\ell\varphi_\ell,\quad\text{and}\quad   v_h(t) = \sum_{\ell=1}^{N_\delta}q_\ell(t)\varphi_\ell \quad\text{for all }t\in T_j.
\end{align*}
The coefficients can be written explicitly as $a_\ell\coloneqq\langle a,\varphi_\ell\rangle_\Omega$, $b_\ell\coloneqq\langle b,\varphi_\ell\rangle_\Omega$, and $q_\ell(t)\coloneqq\langle v_h(t),\varphi_\ell\rangle_\Omega$ with $q_\ell \in S^1(\tria_h)|_{T_j}$.
The expansion of $v_{h}$ shows that one has for almost all $t\in T_j$ the identities 
\begin{align*}
  \langle A_0v_h,v_h\rangle &= \sum_{\ell=1}^{N_\delta}\mu_\ell q_\ell^2,\qquad 
  \langle \partial_tv_h,A_0^{-1}\partial_tv_h\rangle = \langle \mathscr A_0^{-1}\partial_tv_h,\partial_t v_h\rangle_\Omega = \sum_{\ell=1}^{N_\delta}\mu_\ell^{-1}(q_\ell')^2.
\end{align*}
 Hence, the minimization problem~\eqref{eq:SlabEnergy} decouples into
\begin{align}\label{eq:ScalarMinimumEnergy}
  \mathfrak e_{T_j}(a,b) = \sum_{\ell=1}^{N_\delta} \inf_{\substack{{q_\ell\in S^1(\tria_{h})|_{T_j}}\\ q_\ell(t_{j-1})=a_\ell\\
      q_\ell(t_j)=b_\ell}} \int_{T_j} (\mu_\ell q_\ell^2 + \mu_\ell^{-1}(q_\ell')^2)\dt.
\end{align}
We denote by~$S^1_m$ the space of continuous and piecewise linear functions on the partition of~$[0, H]$ into~$m$ intervals of length~$h$.
After shifting the integral and considering~$\mu \coloneqq \mu_{\ell} > 0$ and endpoint values~$\bar a\coloneqq a_{\ell},\bar b\coloneqq b_{\ell}\in \R$, it suffices to consider the minimizer of
\begin{align}\label{eq:OneInterval}
  \inf_{\substack{q\in {%
S^1_m}\\q(0)=\bar a,\; q(H)=\bar b}} \int_0^{H} (  \mu q^2+\mu^{-1}(q')^2)\dt .
\end{align}
As the corresponding functional is strictly convex and coercive, \eqref{eq:OneInterval} admits a unique minimizer. %
Let~$q\in S^1_m$ be arbitrary but fixed with nodal values
\begin{align}\label{eq:DefTau}
  p_i\coloneqq q(ih) \qquad \text{for }i = 0,\dots,m.
\end{align}
We further set $\tau_0\coloneqq h \mu/3+ 1/(h \mu)$ and $\tau_1\coloneqq h \mu/6-1/(h \mu)$.
Exact integration over each fine time interval gives
\begin{align}\label{eq:IntegralToSum}
  \int_0^{H}(\mu q^2+\mu^{-1}(q')^2)\dt=\sum_{i=1}^m(\tau_0\,p_{i-1}^2+2\tau_1\,p_{i-1}p_i+\tau_0\,p_i^2).
\end{align}
The minimization problem in~\eqref{eq:OneInterval} requires the first derivatives of the sum in~\eqref{eq:IntegralToSum} with respect to the interior nodal values~$p_i$ to vanish for all $i = 1,\dots,m-1$. Hence, the nodal values~$p_i$ of the unique minimizer satisfy the Euler--Lagrange equation
\begin{align}\label{eq:EulerLagrange}
  \tau_1\,p_{i-1}+2\tau_0\,p_i+\tau_1\,p_{i+1}=0\qquad\text{for all } i = 1,\dots,m-1.
\end{align}
Therefore, the unique minimizer is characterized as the function $q\in S^1_m$ with~$q(0)=\bar a$ and~$q(H)=\bar b$ satisfying~\eqref{eq:EulerLagrange}. 
We use the abbreviations $\zeta\coloneqq\zeta(h \mu)$ and $\varrho\coloneqq\varrho(h \mu)$ and the convention $0^0\coloneqq1$.
Elementary computations show that
\begin{align}\label{eq:TauHelpers}
    \tau_0+\tau_1=h \mu/2, \quad
    \tau_0-\tau_1=h \mu/6+2/(h \mu) \quad
    \text{and thus} \quad \tau_0^2-\tau_1^2=\varrho^2.
\end{align}
Using the definition of~$\zeta$ in~\eqref{eq:DefZeta}, we divide the numerator and denominator by~$h \mu$ and then use the definitions of~$\tau_0$ and~$\tau_1$ after~\eqref{eq:DefTau}. With this we get~$\zeta=-\tau_1/(\tau_0+\varrho)$ and consequently
\begin{align}\label{eq:HelperIdentities}
    \tau_1+(\tau_0+\varrho)\zeta=0 \quad \text{and} \quad \tau_1\zeta=-\tau_1^2/(\tau_0+\varrho)=\varrho-\tau_0.
\end{align}
Here, we used the third equation in~\eqref{eq:TauHelpers} for the final equality. Using the second identity in~\eqref{eq:HelperIdentities} and afterwards the first one gives
\begin{align}\label{eq:Roots}
    \tau_1\zeta^2+2\tau_0\zeta+\tau_1=\zeta(\varrho-\tau_0)+2\tau_0\zeta+\tau_1=0.
\end{align}
That is,~$\zeta$ is a root of the polynomial~$\tau_1 z^2+2\tau_0 z+\tau_1$. Multiplying~\eqref{eq:Roots} by~$\zeta^{i-1}$ and by~$\zeta^{m-i-1}$ shows that the sequences~$(\zeta^i)_{i=0}^m$ and~$(\zeta^{m-i})_{i=0}^m$ solve the recurrence~\eqref{eq:EulerLagrange}. Due to the linearity of~\eqref{eq:EulerLagrange}, any linear combination of these two solution sequences is also a solution to~\eqref{eq:EulerLagrange}. Let~$\Gamma_{\pm}\in \R$ be constants. We use again that~$|\zeta|<1$ and elementary computations to see that the linear combination~${\bigl(\Gamma_+(\zeta^i+\zeta^{m-i})+\Gamma_-(\zeta^{m-i}-\zeta^i)\bigr)_{i=0}^m}$ takes the values~$\bar a$ at~$i=0$ and~$\bar b$ at~$i=m$ if and only if
\begin{align}\label{eq:GammaPlusMinusFromBoundaryVals}
  \Gamma_+ = \frac{\bar a+\bar b}{2(1+\zeta^m)} \qquad\text{and}\qquad \Gamma_- = \frac{\bar b-\bar a}{2(1-\zeta^m)}.
\end{align}
The nodal values of the unique minimizer of~\eqref{eq:OneInterval} are therefore
\begin{align}\label{eq:GeneralSolution}
p_i = \Gamma_+\,(\zeta^i+\zeta^{m-i}) + \Gamma_-\,(\zeta^{m-i}-\zeta^i) \qquad\text{for }i = 0,\dots, m.
\end{align}
With these nodal values~$p_i$ of the minimizer, we define $g_0\coloneqq \tau_0\,p_0+\tau_1\,p_1$, $g_m\coloneqq \tau_1\,p_{m-1}+\tau_0\,p_m$, and
\begin{align*}
g_i\coloneqq \tau_1\,p_{i-1}+2\tau_0\,p_i+\tau_1\,p_{i+1} \qquad \text{for all } i= 1,\dots, m-1.
\end{align*}
Note that~$g_i = 0$ for~$i = 1,\dots ,m-1$ by~\eqref{eq:EulerLagrange}. We now regroup the sum on the right-hand side of~\eqref{eq:IntegralToSum} by nodes as~$\sum_{i=0}^{m}p_ig_i$. For the minimizer~$q$ of~\eqref{eq:OneInterval} with~$p_0=\bar a$ and~$p_m=\bar b$, this leads to
\begin{align}\label{eq:MinimizerEnergyBoundaryForm}
  \int_0^{H} (\mu q^2+\mu^{-1}(q')^2)\dt = {%
\bar a\,(\tau_0\,\bar a+\tau_1\,p_1)+\bar b\,(\tau_0\,\bar b+\tau_1\,p_{m-1}).}
\end{align}
Multiplying the first identity in~\eqref{eq:HelperIdentities} by~$\zeta^{m-1}$ shows that
\begin{align}\label{eq:HelperIdentityTwo}
    \tau_1\zeta^{m-1}=-(\tau_0+\varrho)\zeta^m.
\end{align}
We multiply~\eqref{eq:GeneralSolution} for~$i=1$ and~$i=m-1$ by~$\tau_1$. Using the second identity in~\eqref{eq:HelperIdentities} and~\eqref{eq:HelperIdentityTwo} to replace~$\tau_1\zeta$ and~$\tau_1\zeta^{m-1}$, respectively, we further get
\begin{equation}\label{eq:HelperIdenitiesThree}
    \begin{aligned}
    \tau_1\,p_1&=\Gamma_+\,(\varrho-\tau_0-(\tau_0+\varrho)\zeta^m)-\Gamma_-\,(\varrho-\tau_0+(\tau_0+\varrho)\zeta^m), \\
    \tau_1\,p_{m-1}&=\Gamma_+\,(\varrho-\tau_0-(\tau_0+\varrho)\zeta^m)+\Gamma_-\,(\varrho-\tau_0+(\tau_0+\varrho)\zeta^m).
\end{aligned}
\end{equation}
Multiplying~\eqref{eq:GammaPlusMinusFromBoundaryVals} by~$(\bar a+\bar b)$ and~$(\bar b-\bar a)$, respectively, yields
\begin{equation}\label{eq:HelperIdentityFour}
    \begin{aligned}
    (\bar a+\bar b)\Gamma_+&=(\bar a+\bar b)^2/(2(1+\zeta^m)),\\
    (\bar b-\bar a)\Gamma_-&=(\bar b-\bar a)^2/(2(1-\zeta^m)).
\end{aligned}
\end{equation}
Using~\eqref{eq:HelperIdenitiesThree} and~\eqref{eq:HelperIdentityFour}, as well as the identity
\begin{align*}
    \tau_0(\bar a^2+\bar b^2)=\frac {\tau_0}2\bigl((\bar a+\bar b)^2+(\bar b-\bar a)^2\bigr),
\end{align*}
the definition of~$\vartheta_{\pm}$ gives
\begin{align}\label{eq:ScalarMinimumClosedForm}
{%
\bar a\,(\tau_0\,\bar a+\tau_1\,p_1)+\bar b\,(\tau_0\,\bar b+\tau_1\,p_{m-1}) = \frac12 \vartheta_+(h \mu)(\bar a+\bar b)^2 + \frac12\vartheta_-(h \mu)(\bar b-\bar a)^2.}
\end{align}
Applying this identity with $\mu=\mu_\ell$, $\bar a=a_\ell$, and $\bar b=b_\ell$ to every term in
\eqref{eq:ScalarMinimumEnergy} yields
\begin{align*}
  \mathfrak e_{T_j}(a,b) &= \frac12 \sum_{\ell=1}^{N_\delta} {%
\vartheta_+(h\mu_\ell)}   (a_\ell+b_\ell)^2 + \frac12 \sum_{\ell=1}^{N_\delta} {%
\vartheta_-(h\mu_\ell)}  (b_\ell-a_\ell)^2.
\end{align*}
Using the orthonormality of the~$\varphi_{\ell}$ and~$\Theta_\pm\varphi_\ell=\vartheta_\pm(h\mu_\ell)\varphi_{\ell}$ shows that
\begin{align*}
  \mathfrak e_{T_j}(a,b)  &=    \frac12\langle\Theta_+(a+b),a+b\rangle_\Omega+\frac12\langle\Theta_-(b-a),b-a\rangle_\Omega.\qedhere
\end{align*}
\end{proof}
We define the global (trace) energy
\begin{align}\label{eq:DefTraceEnergy}
  \mathfrak e(u_H)\coloneqq\sum_{T_j\in\tria_{H}}\mathfrak e_{T_j}\bigl(u_H(t_{j-1}),u_H(t_j)\bigr)\qquad\text{for all }u_H\in X_H.
\end{align}
The following theorem shows that the quotient norm $\lVert z_H\rVert_{Z_H,\mathrm q,0}$ has a closed form in terms of this trace energy.
\begin{theorem}[Quotient norm]\label{thm:QuotientNorm}
For all $z_H=(\lambda_H,u_H)\in Z_H$, we have
\begin{align}\label{eq:QuotientNormClosedForm}
  \lVert z_H\rVert_{Z_H,\mathrm q,0}^2=\lVert\lambda_H\rVert_{Y_0}^2+\mathfrak e(u_H){+\lVert\gamma_{\mathfrak T}u_H\rVert_{L^2(\Omega)}^2}.
\end{align}
Consequently, \eqref{eq:ReferenceQuotientEquivalence} yields
\begin{align*}
  \bigl(\lVert\lambda_H\rVert_{Y_0}^2+\mathfrak e(u_H){+\lVert\gamma_{\mathfrak T}u_H\rVert_{L^2(\Omega)}^2}\bigr)^{1/2}\eqsim\lVert z_H\rVert_{Z_H,\mathrm q}\eqsim\lVert P_H^\textup{cor}z_H\rVert_Z.
\end{align*}
The hidden constants depend on $c_0$ and $C_0$ in~\eqref{eq:ReferenceOperatorEquivalence}, the equivalence constants in~\eqref{eq:EquiHmin}, and the ratio~$M/\beta_{\rm r}$ in~\eqref{eq:IdMinusC-stability}, but are independent of~$h$,~$H$, and~$\delta$.
\end{theorem}
\begin{proof}
Let $z_H=(\lambda_H,u_H)\in Z_H$.
The minimization in the quotient norm decouples in the sense that
\begin{align}\label{eq:SplitQuotientNorm}
  \lVert z_H\rVert_{Z_H,\mathrm q,0}^2 &= \inf_{\substack{\lambda_h\in Y_h\\\Pi_{H}\lambda_h=\lambda_H}} \lVert\lambda_h\rVert_{Y_0}^2 + \inf_{\substack{u_h\in X_h\\{\mathcal I_{H}}u_h=u_H}} \lVert u_h\rVert_{X_0}^2.
\end{align}

\textit{Step 1 (First term).}
Since $\Pi_{H}\lambda_H=\lambda_H \in Y_H\subset Y_h$, the choice $\lambda_h=\lambda_H$ yields
\begin{align*}
  \inf_{\substack{\lambda_h\in Y_h\\\Pi_{H}\lambda_h=\lambda_H}} \lVert\lambda_h\rVert_{Y_0} \leq \lVert\lambda_H\rVert_{Y_0}.
\end{align*}
Conversely, $\Pi_{H}$ is the $Y_0$-orthogonal projection onto $Y_H$, since $A_0$ does not depend on time. Hence, every admissible $\lambda_h$ satisfies
\begin{align*}
  \lVert\lambda_H\rVert_{Y_0} = \lVert\Pi_{H}\lambda_h\rVert_{Y_0} \leq \lVert\lambda_h\rVert_{Y_0}.
\end{align*}
Consequently, we obtain the  identity
\begin{align}\label{eq:LambdaQuotientEquivalence}
  \inf_{\substack{\lambda_h\in Y_h\\\Pi_{H}\lambda_h=\lambda_H}} \lVert\lambda_h\rVert_{Y_0}^2 = \lVert\lambda_H\rVert_{Y_0}^2.
\end{align}

\textit{Step 2 (Second term).}
Recall the trace energy $\mathfrak e(u_H)$ from \eqref{eq:DefTraceEnergy}{ and the norm $\lvert\bigcdot\rvert_{X_0}$ from \eqref{eq:ReferenceNormsXZ}}.
We verify that
\begin{align}\label{eq:TraceEnergyMinimum}
  \inf_{\substack{u_h\in X_h\\{\mathcal I_{H}}u_h=u_H}} \lvert u_h\rvert_{X_0}^2  \mathrel= \mathfrak e(u_H).
\end{align}
We start by showing ``$\geq$''.
Let $u_h\in X_h$ satisfy ${\mathcal I_{H}}u_h=u_H$. Since ${\mathcal I_{H}}$ preserves the values at the coarse temporal nodes, we have $u_h(t_j)=u_H(t_j)$ at every coarse node. Moreover, the definition \eqref{eq:SlabEnergy} of $\mathfrak e_{T_j}$ gives
\begin{align}\label{eq:LocalTraceEnergyIneq}
  \mathfrak e_{T_j} \big(u_H(t_{j-1}),u_H(t_j)\big) &\leq \int_{T_j} \left(\langle A_0u_h,u_h\rangle + \langle\partial_tu_h,A_0^{-1}\partial_tu_h\rangle \right)\dt.
\end{align}
Since~$\partial_t X_h \subseteq Y_h$ and since~$A_0$ is independent of time, we have $g_h\coloneqq\mathscr A_0^{-1}\partial_tu_h\in Y_h$. This yields~$\langle\partial_tu_h,w_h\rangle=\int_J\langle A_0g_h,w_h\rangle\dt\leq\lVert g_h\rVert_{Y_0}\lVert w_h\rVert_{Y_0}$ for all~$w_h \in Y_h$, with equality for~$w_h = g_h$. This gives the identity
\begin{align}\label{eq:DualNormAlt}
    \int_J \langle\partial_tu_h,A_0^{-1}\partial_tu_h\rangle \dt = \lVert \partial_t u_h \rVert_{Y_0^*}^2.
\end{align}
Summing over all coarse intervals in~\eqref{eq:LocalTraceEnergyIneq} yields with~\eqref{eq:DualNormAlt}
\begin{align}\label{eq:TraceEnergyLowerBound}
\begin{aligned}
  \mathfrak e(u_H) \leq \lvert u_h\rvert_{X_0}^2\qquad\text{and consequently}
  \qquad \mathfrak e(u_H) \leq \inf_{\substack{u_h\in X_h\\{\mathcal I_{H}}u_h=u_H}} \lvert u_h\rvert_{X_0}^2.  
\end{aligned}
\end{align}
For the converse inequality ``$\leq$'' in~\eqref{eq:TraceEnergyMinimum}, let $u_j\in X_h|_{T_j}$ denote the unique minimizer of the minimization problem in~\eqref{eq:SlabEnergy} with the endpoint values $a=u_H(t_{j-1})$ and $b=u_H(t_j)$ (see the proof of Lemma~\ref{lem:ExactEnergy}). Let the function $u\colon J \to V_{\delta}$ be obtained by joining on each coarse interval $T_j$ the minimizer~$u_j$.
The local minimizers have the prescribed endpoint values and hence $u\in X_h$. Summing in~\eqref{eq:LocalTraceEnergyIneq} over the local energies, using the minimizing property of the~$u_j$ together with~\eqref{eq:DefTraceEnergy} and~\eqref{eq:DualNormAlt} for $\lVert\partial_tu\rVert_{Y_0^*}^2$, yields
\begin{align}\label{eq:MinimizerLiftEnergy}
  \lvert u\rvert_{X_0}^2 = \mathfrak e(u_H).
\end{align}
Since  %
$u$ satisfies ${\mathcal I_{H}}u=u_H$ and is admissible in the discrete minimization, \eqref{eq:MinimizerLiftEnergy}  %
and~\eqref{eq:TraceEnergyLowerBound} imply~\eqref{eq:TraceEnergyMinimum}.

\textit{Step 3 (Combining results).}
 Since the final time $\mathfrak T=t_N$ is a coarse node, every $u_h\in X_h$ with ${\mathcal I_{H}}u_h=u_H$ satisfies $\gamma_{\mathfrak T}u_h=\gamma_{\mathfrak T}u_H$. Thus,~\eqref{eq:ReferenceNormsXZ} and \eqref{eq:TraceEnergyMinimum} give 
 \begin{align*}
     \inf_{\substack{u_h\in X_h\\{\mathcal I_{H}}u_h=u_H}} \| u_h\|_{X_0}^2 = \mathfrak e(u_H)+\lVert\gamma_{\mathfrak T}u_H\rVert_{L^2(\Omega)}^2.
 \end{align*}
 Using~\eqref{eq:SplitQuotientNorm} and~\eqref{eq:LambdaQuotientEquivalence} yields~\eqref{eq:QuotientNormClosedForm} as claimed.
\end{proof}
\subsection{Realization of the Riesz lift}\label{subsec:RieszRealization}
Despite the  %
closed form of the norm $\lVert \bigcdot \rVert_{{Z_H,\mathrm q,0}}$ in Lemma~\ref{lem:ExactEnergy} and Theorem~\ref{thm:QuotientNorm}, the evaluation of the Riesz lift associated with  the trace energy~${\mathfrak{e}}$ in its~$X_H$-component remains costly, since the contributions from neighboring coarse time intervals are coupled through their common nodal values, cf.~\eqref{eq:TraceEnergyNodal} below.
We remedy this drawback using the  %
temporal diagonalization of~\cite{NeuS19}.  %
More precisely, we diagonalize  the trace energy~${\mathfrak{e}}$ by leveraging discrete cosine transforms, which in Lemma~\ref{lem:EnergyDiagonalization} are shown to decouple neighboring coarse time nodes in the computation of the energy.  %
Recall that $\tria_{H}$ has nodes $t_j=jH$ for $j=0,\dots,N$.
Moreover, for all $a,b\in V_{\delta}$ the parallelogram identity yields
\begin{equation}\label{eq:ParallelogramIdentity}
    \begin{aligned}
 & \frac12\langle\Theta_{{%
+}}(a+b),a+b\rangle_\Omega + \frac12\langle\Theta_{{%
-}}(b-a),b-a\rangle_\Omega \\
  &\qquad= \langle\Theta_{{%
+}} a,a\rangle_\Omega + \langle\Theta_{{%
+}} b,b\rangle_\Omega + \frac12  \langle(\Theta_{{%
-}}-\Theta_{{%
+}})(b-a),b-a\rangle_\Omega.
\end{aligned}
\end{equation}
For any $u_H \in X_H$, we denote its nodal values at coarse time steps by $u_j \coloneqq u_H(t_j) \in V_{\delta}$ for all $j=0,\dots,N$.
Recall the  trace energy ${\mathfrak e}(u_H)$ defined in  \eqref{eq:DefTraceEnergy}. Using Lemma~\ref{lem:ExactEnergy} and~\eqref{eq:ParallelogramIdentity} yields with
 $\beta_0\coloneqq\beta_N\coloneqq1/2$ and $\beta_j\coloneqq1$ for all $j=1,\dots,N-1$ the identity
\begin{align}\label{eq:TraceEnergyNodal}
  &{\mathfrak e}(u_H) = \sum_{j=0}^N \beta_j \langle  %
2\Theta_+u_j,u_j \rangle_\Omega + \sum_{j=1}^N \langle  %
\frac12(\Theta_--\Theta_+)(u_j-u_{j-1}),u_j-u_{j-1} \rangle_\Omega.
\end{align}
Following the ideas in~\cite{NeuS19}, we exploit the tensor-product structure of~\eqref{eq:TraceEnergyNodal}: A diagonal time matrix~$\operatorname{diag}(\beta_0,\ldots,\beta_N)$ in a Kronecker product with~$2\Theta_{+}$ for the first sum and a time matrix~$D^\top D$, where~$D$ is a time difference matrix, in a Kronecker product with~$\frac12 (\Theta_{-} - \Theta_{+})$ for the second. For this purpose, we use the discrete cosine
transform of type~I (DCT-I), see \cite{Str99}. Its normalized cosine
modes are, with ${\omega_0} = 1 = {\omega_N}$ and ${\omega_k} = 2^{1/2}$ for $k=1,\dots,N-1$,
\begin{align}
  \psi_k^j \coloneqq \frac{{\omega_k}}{\sqrt{N}} \cos\left(\frac{kj\pi}{N}\right) \quad\text{and}\quad \eta_k \coloneqq 2 \sin\left(\frac{k\pi}{2N}\right) \quad\text{for all }j,k=0,\dots,N.\notag
\end{align}
The following proposition summarizes the DCT-I identities used below. The resulting corollary gives the inverse transform.
\begin{proposition}[DCT-I]\label{prop:DCT-I}

The vectors $\psi_k=(\psi_k^j)_{j=0}^N$ are orthonormal with respect to the $\ell^2$-inner product weighted by $(\beta_j)_{j=0}^N$, that is,
\begin{align*}
  \sum_{j=0}^N\beta_j\psi_k^j\psi_\ell^j = \delta_{k\ell} \qquad\text{for all }k,\ell =0,\dots,N.
\end{align*}
The cosine modes~$\psi_k$ with $k=0,\dots,N$ solve  the eigenvalue problems
\begin{align}\label{eq:DCTGeneralizedEigenproblem}
  \sum_{j=1}^N (\psi_k^j-\psi_k^{j-1})(v_j-v_{j-1}) = \eta_k^2 \sum_{j=0}^N \beta_j\psi_k^jv_j \qquad \text{for all }(v_j)_{j=0}^N\in\mathbb R^{N+1}.
\end{align}
\end{proposition}
\begin{proof}
The proof follows from \cite[Sec.~4]{Str99} and elementary computations.
\end{proof}

We identify any $u_H \in X_H$ with its nodal values $(u_j)_{j=0}^N \in V_{\delta}^{N+1}$ and set
\begin{align}
  \widehat u_k  \coloneqq \sum_{j=0}^N \beta_j\psi_k^ju_j \in V_{\delta}  \qquad\text{for all }u_H \in X_H\text{ and }k=0,\dots,N.\notag
\end{align}
We denote the corresponding transformation by 
\begin{align*}
 \Phi_H\colon X_H \to X_H \qquad\text{with}\qquad u_H \mapsto \widehat u_H \coloneqq (\widehat u_k)_{k=0}^N.
\end{align*}
\begin{corollary}[Inverse DCT-I]\label{cor:InverseDCT-I}
Every $u_H\in X_H$ satisfies
\begin{align*}
  u_j = \sum_{k=0}^N \psi_k^j\widehat u_k \qquad\text{for all }j=0,\dots,N.
\end{align*}
Consequently, the $j$-th component of the inverse transformation is given by
\begin{align*}
  (\Phi_H^{-1}\widehat u_H)_j = \sum_{k=0}^N\psi_k^j\widehat u_k\qquad\text{for all }j = 0,\dots,N.
\end{align*}
\end{corollary}
\begin{proof}
This follows directly from Proposition~\ref{prop:DCT-I} and elementary computations.
\end{proof}
The representation of the trace energy in \eqref{eq:TraceEnergyNodal} couples neighboring coarse time nodes through the differences of their nodal values. The following lemma shows that the discrete cosine transform (DCT-I) diagonalizes this quadratic form in time. More precisely, when expressed in terms of the transformed coefficients $\widehat{u}_H$, the trace energy decomposes into independent contributions from the individual temporal modes, involving the operators 
\begin{align}\label{eq:ModalOperator}
  \mathscr D_k \coloneqq  {%
2\Theta_+ + \frac{\eta_k^2}{2}(\Theta_--\Theta_+)} \colon V_{\delta} \to V_{\delta} \qquad\text{for all }k=0,\dots,N.
\end{align}
With $\eta_k^2=4\sin^2(k\pi/(2N))$, we have
\begin{align*}
\mathscr D_k=2\cos^2(k\pi/(2N))\Theta_++2\sin^2(k\pi/(2N))\Theta_-.
\end{align*}
Since both operators~$\Theta_{\pm}$ are self-adjoint and positive definite and the prefactors can never be zero at the same time, the operator $\mathscr D_k$ is self-adjoint and positive definite, too.
\begin{lemma}[Diagonalization]\label{lem:EnergyDiagonalization}
For all $u_H\in X_H$, the trace energy diagonalizes as
\begin{align}
  {\mathfrak e}(u_H)  = \sum_{k=0}^N \langle\mathscr D_k\widehat u_k,\widehat u_k \rangle_\Omega.\notag
\end{align}
\end{lemma}
\begin{proof}
Corollary~\ref{cor:InverseDCT-I} and the orthogonality relation in Proposition~\ref{prop:DCT-I}  yield
\begin{align*}
  \sum_{j=0}^N \beta_j \langle  %
2\Theta_+ u_j,u_j \rangle_\Omega = \sum_{j,k,\ell=0}^N \beta_j\psi_k^j \psi_\ell^j \langle  %
2\Theta_+ \widehat u_k,\widehat u_\ell \rangle_\Omega = \sum_{k=0}^N \langle  %
2\Theta_+ \widehat u_k,\widehat u_k \rangle_\Omega.
\end{align*}
Similarly, the eigenvalue relation \eqref{eq:DCTGeneralizedEigenproblem} together with Proposition~\ref{prop:DCT-I} gives
\begin{align*}
  &\sum_{j=1}^N \langle  %
\frac12(\Theta_--\Theta_+)(u_j-u_{j-1}), u_j-u_{j-1} \rangle_\Omega \\
  &\qquad= \sum_{j=1}^N\sum_{k,\ell=0}^N (\psi_k^j-\psi_k^{j-1})(\psi_\ell^j-\psi_\ell^{j-1}) \langle
\frac12(\Theta_--\Theta_+)\widehat u_k,\widehat u_\ell \rangle_\Omega\\
  &\qquad = \sum_{k=0}^N \eta_k^2 \langle  %
\frac12(\Theta_--\Theta_+)\widehat u_k, \widehat u_k \rangle_\Omega.
\end{align*}
With~\eqref{eq:TraceEnergyNodal}, this concludes the proof.
\end{proof}
We define the operator
\begin{align}\label{eq:DiagonalizedRieszMap}
  \mathscr P_H^X \coloneqq  \Phi_H^\top  \operatorname{diag}(\mathscr D_0,\dots,\mathscr D_N)\, \Phi_H \colon X_H\to X_H^*.
\end{align}
In other words, for all $u_H,v_H\in X_H$ we have 
\begin{align}\label{eq:PHXinSumForm}
  \langle \mathscr P_H^X u_H,v_H\rangle =  \sum_{k=0}^N  \langle\mathscr D_k \widehat u_k,\widehat v_k \rangle_\Omega.
\end{align}
As previously stated, each of the~$\mathscr D_k$ is self-adjoint. Thus,~$\mathscr P_H^X$ is self-adjoint. Furthermore, the positive definiteness of~$\mathscr D_k$ and the injectivity of~$\Phi_H$ from Corollary~\ref{cor:InverseDCT-I} imply for any~$u_H\in X_H\setminus\lbrace0\rbrace$ that
\begin{align*}
    \langle\mathscr P_H^Xu_H,u_H\rangle=\sum_{k=0}^N\langle\mathscr D_k\widehat u_k,\widehat u_k\rangle_\Omega>0.
\end{align*}
Hence, the operator~$\mathscr P_H^X$ is positive definite.
We equip $X_H$ with the inner product and induced norm, for all $u_H,v_H\in X_H$,
\begin{align*}
  \langle u_H,v_H\rangle_{\widehat X_H} \coloneqq \langle\mathscr P_H^X u_H,v_H\rangle\qquad \text{and}\qquad \lVert u_H\rVert_{\widehat X_H}^2 \coloneqq  \langle u_H,u_H\rangle_{\widehat X_H}.
\end{align*}
In other words, $\mathscr P_H^X$ is the Riesz map of $\lVert\bigcdot\rVert_{\widehat X_H}$. 
The Riesz map $R_H^Y\colon Y_H\to Y_H^*$  associated with the norm $\lVert\bigcdot\rVert_Y$ on $Y_H$ is defined by 
\begin{align*}
    \langle R_H^Y\lambda_H,y_H\rangle\coloneqq\int_J\langle A(t)\lambda_H,y_H\rangle\dt\qquad\text{for all }\lambda_H,y_H\in Y_H.
\end{align*}
We introduce for all $(\lambda_H,u_H)\in Z_H$ the squared norm
\begin{align}\label{eq:PreconditionerNorm}
 \lVert(\lambda_H,u_H)\rVert_{\widehat Z_H}^2 \coloneqq \lVert\lambda_H\rVert_Y^2+\lVert u_H\rVert_{\widehat X_H}^2+\lVert\gamma_{\mathfrak T}u_H\rVert_{L^2(\Omega)}^2.
\end{align}
The Riesz map associated with this norm is 
\begin{align}\label{eq:FinalFullRieszLift}
    R_H\coloneqq\operatorname{diag}(R_H^Y,R_H^X)\colon Z_H\to Z_H^*\qquad\text{with}\qquad R_H^X\coloneqq\mathscr P_H^X+\gamma_{\mathfrak T}^\top\gamma_{\mathfrak T}.
\end{align}
\begin{lemma}[Preconditioner norm equivalence]\label{lem:PreconditionerNorm}
For all~$z_H\in Z_H$ we have that
\begin{align}\label{eq:PreconditionerNormEquivalence}
 \min\lbrace c_0,1\rbrace\,\lVert z_H\rVert_{Z_H,\mathrm q,0}^2\leq\lVert z_H\rVert_{\widehat Z_H}^2\leq\max\lbrace C_0,1\rbrace\,\lVert z_H\rVert_{Z_H,\mathrm q,0}^2.
\end{align}
\end{lemma}
\begin{proof}
By Theorem~\ref{thm:QuotientNorm} and Lemma~\ref{lem:EnergyDiagonalization}, we have
$$\lVert z_H\rVert_{Z_H,\mathrm q,0}^2=\lVert\lambda_H\rVert_{Y_0}^2+\lVert u_H\rVert_{\widehat X_H}^2+\lVert\gamma_{\mathfrak T}u_H\rVert_{L^2(\Omega)}^2.$$ 
Using the definition~\eqref{eq:PreconditionerNorm}, we note that the quotient and preconditioner norms use the same norm on the~$X_H$-component~$u_H$. Integrating~\eqref{eq:ReferenceOperatorEquivalence} over $J$ gives $c_0\lVert\lambda_H\rVert_{Y_0}^2\leq\lVert\lambda_H\rVert_Y^2\leq C_0\lVert\lambda_H\rVert_{Y_0}^2$, which proves \eqref{eq:PreconditionerNormEquivalence}.
\end{proof}
Due to Lemma~\ref{lem:PreconditionerNorm} and equation~\eqref{eq:ReferenceQuotientEquivalence}, we have the uniform equivalence
\begin{align*}
    \lVert\bigcdot\rVert_{\widehat Z_H} \eqsim \lVert P_H^\textup{cor}\bigcdot\rVert_Z.
\end{align*}
The hidden equivalence constants depend only on those in Theorem~\ref{thm:QuotientNorm}. Thus, when using~$R_H$ as the preconditioner for MINRES, we get a bound for the convergence rate in Proposition~\ref{prop:minres-convergence} that does not depend on~$h$, $H$, or the spatial discretization.

It remains to discuss the application of the Riesz lift $R_H^{-1}$ to data $(g_H,f_H)\in Z_H^*=Y_H^*\times X_H^*$. By the block diagonal
structure of~$R_H$ in~\eqref{eq:FinalFullRieszLift}, the two components of $(\lambda_H,u_H)\coloneqq R_H^{-1}(g_H,f_H) = ((R_H^Y)^{-1} g_H, (R_H^X)^{-1} f_H)$ can be computed independently.
The evaluation of $(R_H^Y)^{-1}$ is straightforward and requires one solve per coarse time interval in the sense that $((R_H^Y)^{-1} g_H)|_{T_j} = \xi_j \indicator_{T_j}$ with $\xi_j \in V_\delta$ and $T_j \in \tria_H$ is characterized with time average $\bar A_j \coloneqq H^{-1} \int_{T_j} A(t) \dt \in \mathcal{L}_{\rm is}(V_\delta,V_\delta^*)$ by
\begin{align*}
\langle \bar A_j  \xi_j, v_\delta \big\rangle = H^{-1} \langle g_H, v_\delta \indicator_{T_j}  \rangle\qquad \text{for all }v_\delta \in V_\delta.
\end{align*}
Each of these $N$ spatial problems can be solved in parallel. Moreover, replacing $\bar A_j$ by a spectrally equivalent preconditioner allows for an efficient evaluation. 
For the $X_H$-component, the equation $R_H^X u_H = f_H$ reads for all $v_H \in X_H$ with nodal values $(v_j)_{j=0}^N \subset V_\delta$
\begin{align}\label{eq:PreImage}
  \langle \mathscr P_H^Xu_H,v_H\rangle+\langle u_N,v_N\rangle_\Omega
  =\langle f_H,v_H\rangle.
\end{align}
Let $f_0,\dots,f_N\in V_\delta^*$ denote the unique functionals such that 
\begin{align}\label{eq:fHinSumForm}
  \langle f_H,v_H\rangle =\sum_{j=0}^N\langle f_j,v_j\rangle =\sum_{k=0}^N\langle\widetilde f_k,\widehat v_k\rangle\qquad\text{with} \qquad \widetilde f_k\coloneqq\sum_{j=0}^N\psi_k^j f_j.
\end{align}
Inserting this representation and $v_N=\sum_{k=0}^N\psi_k^N\widehat v_k$ into~\eqref{eq:PreImage} and using~\eqref{eq:PHXinSumForm} yields
\begin{align}\label{eq:ModalProblem}
  \langle\mathscr D_k\widehat u_k+\psi_k^N u_N,w\rangle_\Omega = \langle\widetilde f_k,w\rangle   \qquad\text{for all }w\in V_\delta \text{ and }k=0,\dots,N.
\end{align}
The temporal modes are coupled only through the final value~$u_N$. To isolate this coupling, let $\check u_H\coloneqq(\mathscr P_H^X)^{-1}f_H$. Its modal coefficients solve the $N+1$ independent spatial problems
\begin{align}\label{eq:SpatialProblems}
  \langle \mathscr D_k\widehat{\check u}_k,w\rangle_\Omega = \langle\widetilde f_k,w\rangle \qquad\text{for all }w\in V_\delta \quad\text{and }k=0,\dots,N.
\end{align}
Subtracting~\eqref{eq:SpatialProblems} from~\eqref{eq:ModalProblem} yields
\begin{align*}
  \langle \mathscr D_k(\widehat u_k-\widehat{\check u}_k),
  w\rangle_\Omega
  = -\psi_k^N\langle u_N,w\rangle_\Omega
  \qquad\text{for all }w\in V_\delta
  \quad\text{and }k=0,\dots,N.
\end{align*}
Since $\mathscr D_k$ is self-adjoint and positive definite, testing with $\mathscr D_k^{-1}w$ gives
\begin{align*}
  \langle\widehat u_k,w\rangle_\Omega
  =\langle\widehat{\check u}_k,w\rangle_\Omega
  -\psi_k^N\langle\mathscr D_k^{-1}u_N,w\rangle_\Omega
  \qquad\text{for all }w\in V_\delta.
\end{align*}
Evaluating the inverse DCT-I at~$t_N = \mathfrak T$ leads to the additional spatial problem
\begin{align*}
  (\mathrm{Id}+\mathscr G_N)u_N=\check u_N\qquad\text{and} \qquad\mathscr G_N\coloneqq\sum_{k=0}^N(\psi_k^N)^2\mathscr D_k^{-1}.
\end{align*}
Since each $\mathscr D_k$ is self-adjoint and positive definite, so is $\mathrm{Id}+\mathscr G_N$.
Once $u_N$ is known, all modal coefficients can be corrected in parallel and the inverse DCT-I recovers~$u_H$.
\begin{remark}[Simplified computation]\label{rem:simplComp}
We can omit the final-time trace term by replacing $R_H^X$ by $\mathscr P_H^X$. This leads to an equivalent norm as long as $\mathfrak T$ does not tend to zero, cf.~\cite[Lem.~2]{SteS23}. However, our numerical experiments indicate better performance when using $R_H^X$ instead of $\mathscr P_H^X$. 
\end{remark}
The operators $\mathscr D_k$ and $\mathscr G_N$ are functions of the same spatial operator~$\mathscr A_0$. 
The remainder of this section discusses their computation.

\subsubsection{Exact application of the Riesz lift via spatial diagonalization}\label{subsubsec:Precond1}
We aim at solving the spatial problems in \eqref{eq:SpatialProblems}.
The definitions of~$\mathscr D_k$ in~\eqref{eq:ModalOperator} and~$\Theta_{\pm}$ in~\eqref{eq:DefVartheta} yield
\begin{align}\label{eq:DefChik}
    \mathscr D_k=\chi_k(h\mathscr A_0) \qquad \text{with} \qquad \chi_k\coloneqq 2\vartheta_++\frac{\eta_k^2}{2}(\vartheta_--\vartheta_+).
\end{align}
Using the eigenbasis from~\eqref{eq:EV_A}, the solution to~\eqref{eq:SpatialProblems} can be computed efficiently with the formula
\begin{align}\label{eq:ApplyDkInverse}
    \widehat{\check u}_k=\sum_{\ell=1}^{N_\delta} c_{k\ell} \varphi_\ell\qquad\text{with}\qquad   c_{k\ell}\coloneqq
  \frac{\langle\widetilde f_k,\varphi_\ell\rangle}{\chi_k(h\mu_\ell)}.
\end{align}
For tensor-product $Q_1$ elements on uniform Cartesian grids of rectangular domains and $A_0$ given by the discrete Dirichlet Laplacian, the change of basis can be realized by fast discrete sine transforms.
The additional spatial problem for $u_N$ is diagonal in the same eigenbasis. Indeed, we have
\begin{align*}
  \mathscr G_N\varphi_\ell=G_{N\ell}\varphi_\ell \qquad\text{with}\qquad G_{N\ell}\coloneqq\sum_{k=0}^N \frac{(\psi_k^N)^2}{\chi_k(h\mu_\ell)}.
\end{align*}
The numbers $G_{N\ell}$ can be precomputed before the MINRES iteration. Since $\check u_N=\sum_{k=0}^N\psi_k^N \widehat{\check u}_k$ by Corollary~\ref{cor:InverseDCT-I}, we obtain with~\eqref{eq:ApplyDkInverse}
\begin{align*}
  \langle u_N,\varphi_\ell\rangle_\Omega = \frac{\langle\check u_N,\varphi_\ell\rangle_\Omega}{1+G_{N\ell}} = \frac{\sum_{k=0}^N\psi_k^N c_{k\ell}}{1+G_{N\ell}}.
\end{align*}
Testing~\eqref{eq:ModalProblem} with $w=\varphi_\ell$ thus yields the corrected coefficients
\begin{align*}
  \langle\widehat u_k,\varphi_\ell\rangle_\Omega = c_{k\ell} -\frac{\psi_k^N}{\chi_k(h\mu_\ell)} \langle u_N,\varphi_\ell\rangle_\Omega.
\end{align*}
Finally, transforming the corrected coefficients back to the spatial finite element basis and applying the inverse DCT-I in Corollary~\ref{cor:InverseDCT-I} yields the nodal values of~$u_H$.

\subsubsection{A spectrally equivalent preconditioner on general spatial meshes}
In general, fast eigendecompositions of $\mathscr A_0$ are not available.  In such cases, we replace the functions~$\chi_k$ from~\eqref{eq:DefChik} by the rational functions
\begin{align*}
  \widetilde\chi_k(\nu)\coloneqq\frac{2(m\nu+\eta_k)^2}{m\nu\,\bigl(2+m\nu\,(1+\nu/\sqrt{12})^{-1}\bigr)}\qquad\text{for all }\nu>0\text{ and }k=0,\dots,N.
\end{align*}
We use these weights to define the symmetric operator
\begin{align*}
    \widetilde{\mathscr P}_H^X\coloneqq\Phi_H^\top\operatorname{diag}\bigl(\widetilde\chi_0(h\mathscr A_0),\dots,\widetilde\chi_N(h\mathscr A_0)\bigr)\,\Phi_H\colon X_H\to X_H^*.
\end{align*}
\begin{lemma}[Equivalent modal weights]\label{lem:ModalWeightEquivalence}
We have for all $\nu>0$ and $k=0,\dots,N$
\begin{align*}
  (4\sqrt2)^{-1} \widetilde\chi_k(\nu)\leq\chi_k(\nu)
  \leq 4 \widetilde\chi_k(\nu).
\end{align*}
\end{lemma}
\begin{proof}
Given $\nu > 0$, we set $a\coloneqq \nu/2$, $\kappa\coloneqq  ma/(1+ma)$, and $\rho\coloneqq \varrho(\nu)=\sqrt{1+a^2/3}$. Factoring~\eqref{eq:DefZeta} gives $\zeta \coloneqq \zeta(\nu)=(\rho-a)/(\rho+a) \in (-1,1)$. 

\textit{Step 1 (Auxiliary result).}
We claim that
\begin{align*}
  \frac{\kappa}{2}\leq r_m \leq 2\kappa \qquad\text{with }r_j\coloneqq\frac{1-\zeta^j}{1+\zeta^j}\text{ for }j\in\mathbb N.
\end{align*}
If $\zeta\geq0$, then a calculation reveals that $r_1=a/\rho$ and $r_{j+1}=(r_j+r_1)/(1+r_jr_1)\leq r_j+r_1$, implying that $r_m \leq mr_1 \leq ma$ and $r_m\leq\min\{1,ma\}\leq2\kappa$.
Moreover, since $0\leq\zeta<1$, the geometric sum satisfies
\begin{align*}
m(1-\zeta)\zeta^{m-1} \leq (1-\zeta)\sum_{j=0}^{m-1}\zeta^j = 1-\zeta^m.
\end{align*}
This and $\rho\leq1+a$ yield the claimed lower bound by
\begin{align*}
  \frac1{r_m} = \frac{1+\zeta^m}{1-\zeta^m} = 1+\frac{2\zeta^m}{1-\zeta^m} \leq 1+\frac{2\zeta}{m(1-\zeta)} =1+\frac{\rho-a}{ma} \leq1+\frac1{ma} =\frac1\kappa.
\end{align*}
If $\zeta<0$, then $|\zeta^m|\leq|\zeta|$ implies in combination with $1+a \leq 2 \rho$
\begin{align*}
\frac{\kappa}{2} \leq \frac{1}{\sqrt 3} \leq \frac{\rho}{a} = \frac{1 + \zeta}{1 -\zeta } \leq r_m = \frac{1-\zeta^m}{1+\zeta^m} \leq \frac{1-\zeta}{1+\zeta} = \frac{a }{\rho} \leq \frac{2a}{1+a} \leq \frac{2ma}{1+ma}  = 2 \kappa. 
\end{align*}

\textit{Step 2 (Conclusion).}
By~\eqref{eq:DefVartheta}, we have $\vartheta_+(\nu)=\rho r_m$ and $\vartheta_-(\nu)=\rho/r_m$.
Hence, with $s\coloneqq\eta_k/2\in[0,1]$ and $Q\coloneqq(1-s^2)\kappa+s^2/\kappa$, the bounds on $r_m$
and~\eqref{eq:DefChik} yield
\begin{align*}
    \frac Q2\leq\frac{\chi_k(\nu)}{2\rho} = (1-s^2)r_m+\frac{s^2}{r_m}\leq 2Q.
\end{align*}
On the other hand, we have with $D \coloneqq  1+a/\sqrt3$ the identity
\begin{align}\label{eq:ChiTildeFactors}
 \frac{\widetilde\chi_k(\nu)}{2\rho} = \frac{D(1+ma)}{\rho(ma+D)}\,\frac{(ma+s)^2}{ma(1+ma)}.
\end{align}
Since $\rho\leq D\leq\sqrt2\rho$ and $1\leq D\leq1+ma$, the first factor lies in $[1/2,\sqrt2]$.
Moreover, we have
\begin{align*}
  ma(1+ma)Q=(ma)^2+2mas^2+s^2\leq(ma+s)^2\leq2((ma)^2+s^2).
\end{align*}
Hence, the second factor in \eqref{eq:ChiTildeFactors} is in $[Q,2Q]$ and consequently we obtain
\begin{align*}
  \frac Q2\leq\frac{\widetilde\chi_k(\nu)}{2\rho} \leq 2\sqrt2\,Q.
\end{align*}
Combining this estimate with the bounds on
$\chi_k(\nu)/(2\rho)$ yields
\begin{align*}
  \frac{1}{4\sqrt2} & \leq\frac{\chi_k(\nu)}{\widetilde\chi_k(\nu)} \leq 4. \qedhere
\end{align*}
\end{proof}
Lemma~\ref{lem:ModalWeightEquivalence} shows that $\widetilde{\mathscr P}_H^X$ is uniformly spectrally equivalent to $\mathscr P_H^X$. In combination with Remark~\ref{rem:simplComp}, this proves that $\widetilde{\mathscr P}_H^X$ and $R_H^X$ induce uniformly equivalent norms provided that $\mathfrak T$ remains bounded away from zero.
The computation of $(\widetilde{\mathscr P}_H^X)^{-1}$ uses the mass operator $M_\delta\colon V_\delta\to V_\delta^*$ defined by 
\begin{align*}
  \langle M_\delta v,w\rangle \coloneqq\langle v,w\rangle_\Omega \qquad\text{for all }v,w\in V_\delta.
\end{align*}
We define the self-adjoint and positive definite operators
\begin{align*}
  B_k\coloneqq HA_0+\eta_k M_\delta \qquad\text{and}\qquad C_h\coloneqq M_\delta+\frac{h}{\sqrt{12}}A_0.
\end{align*}
Since $mh=H$, we have
\begin{align*}
  \widetilde\chi_k(h\mu)^{-1} = \frac{2H\mu+H^2\mu^2(1+h\mu/\sqrt{12})^{-1}}{2(H\mu+\eta_k)^2}.
\end{align*}
This identity holds with $\mu$ replaced by $\mathscr A_0$. Moreover, since $\mathscr A_0=M_\delta^{-1}A_0$, we have
\begin{align*}
  (H\mathscr A_0+\eta_k\mathrm{Id})^{-1} &=B_k^{-1}M_\delta\qquad\text{and}\qquad
  (\mathrm{Id}+h\mathscr A_0/\sqrt{12})^{-1} = C_h^{-1}M_\delta.
\end{align*}
Combining these identities yields
\begin{align*}
  \widetilde\chi_k(h\mathscr A_0)^{-1}M_\delta^{-1} = \frac12 B_k^{-1} \bigl(2HA_0+H^2A_0 C_h^{-1}A_0\bigr)B_k^{-1}.
\end{align*}
Thus, each temporal mode can be computed by two solves with $B_k$ and one solve with $C_h$. 
\section{Numerical experiments}
\label{sec:numExperiments}
In this section, we present numerical experiments that illustrate the performance of the method. 
We refer to our method in \eqref{eq:OperatorEq1} as OiT (Orthogonal-in-Time) and denote its solution by $z_H = (\lambda_H,u_H) \in Z_H$ and its corrected functions by $(\lambda_H^\textup{cor},u_H^\textup{cor}) = (1-\mathcal C)z_H$. 
We solve \eqref{eq:OperatorEq1} by Algorithm~\ref{alg:minres_op} with the Riesz map \eqref{eq:FinalFullRieszLift}, applying the inverse of its $X_H$-block as described in Section~\ref{subsubsec:Precond1}.
The spatial discretization $V_\delta$ uses $Q_1$ elements with uniform partitions of the domain into cells of size and shape $[0,\delta]^d$. 
We set~$A_0$ as the discrete Laplacian. 
The convergence criterion for Algorithm~\ref{alg:minres_op} is given by
\begin{equation*}
\lVert r_H^{(k)}\rVert_{R_H^{-1}} \leq 10^{-12}\lVert b_H\rVert_{R_H^{-1}}.
\end{equation*} 
To generate discontinuous oscillations in the coefficient $\mathfrak a$, we divide the time interval~$J$ into equally sized subintervals of length~$\epsilon_{\mathfrak a}$. On each subinterval, a random value in~$\{ 0,1\}$ is sampled prior to computation. 
Let~$\alpha\colon J \rightarrow \{0,1\}$ be the piecewise constant function that takes the sampled value on each subinterval. All implementations are in Python, using DOLFINx~\cite{BarDD23}, NumPy~\cite{HarMW20}, and SciPy~\cite{VirGO20} for the finite element assembly. The parallelization of OiT uses mpi4py~\cite{DalF21,DalKP11}. 
We compare OiT with the midpoint version of the Crank--Nicolson (CN) scheme in PETSc~\cite{BalAA26} using the same spatial discretization $V_\delta$.

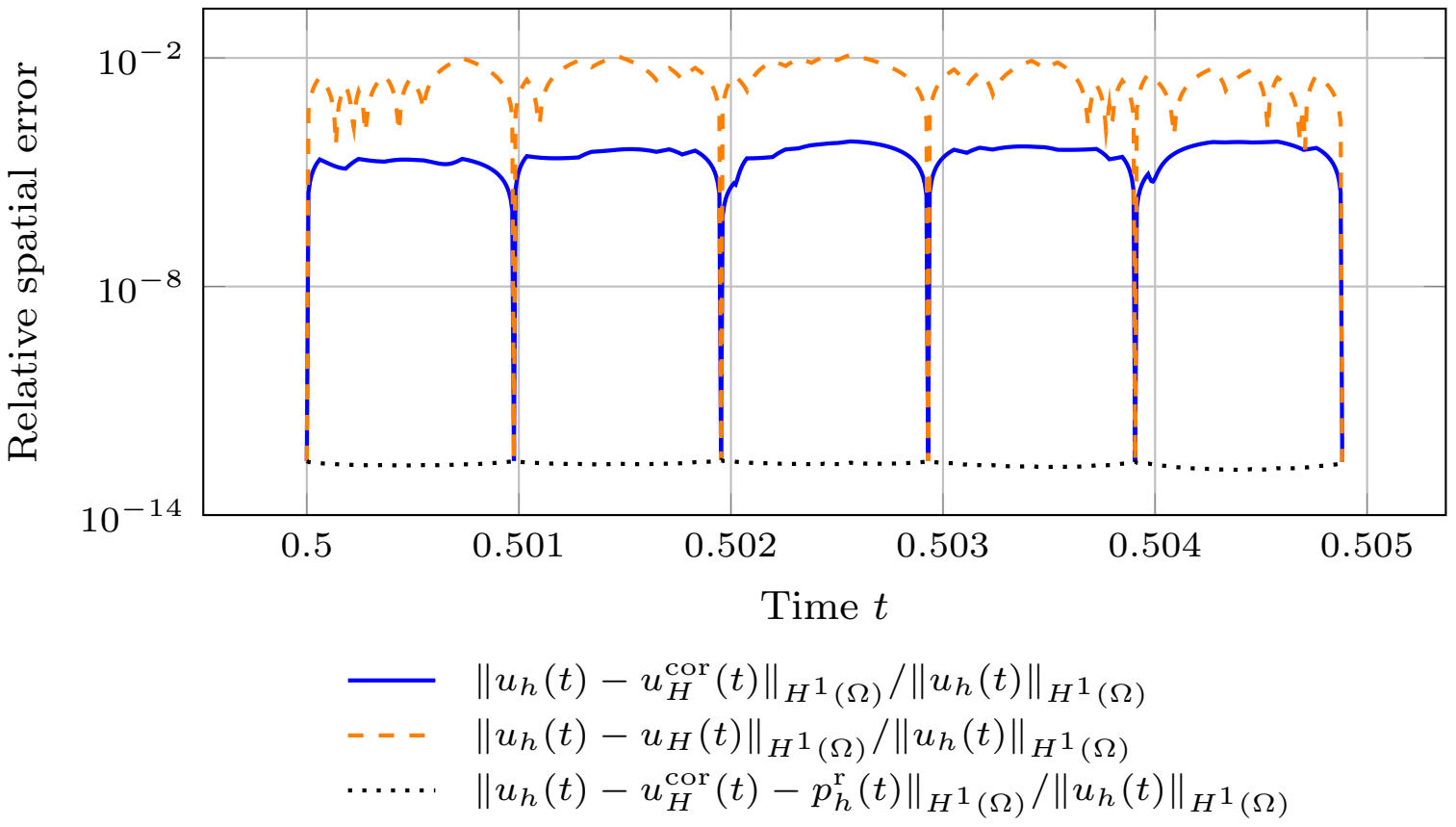
\begin{figure}[tbp]
\centering
\setlength{\abovecaptionskip}{2pt}

\begin{tikzpicture}
\begin{axis}[
  width=0.8\textwidth,height=0.4\textwidth,
  xlabel={Time $t$},ylabel={Relative spatial error},grid=major,ymode=log,
  xticklabel style={/pgf/number format/fixed,/pgf/number format/precision=4},
  tick label style={font=\scriptsize},label style={font=\footnotesize},
  legend style={font=\scriptsize,draw=none,fill=none,column sep=5pt,
                at={(0.5,-0.25)},anchor=north},
  legend columns=1,legend cell align=left,
  ymin = 1e-14,
]
\addplot[blue,thick]
  table[col sep=comma,x=time,y=H1_relative] {\exampleoneplots/example1_five_interval_errors.csv};
\addlegendentry{$\lVert u_h(t) - u_H^\textup{cor}(t) \rVert_{H^1(\Omega)}/\lVert u_h(t)\rVert_{H^1(\Omega)}$}
\addplot[orange,dashed,thick]
  table[col sep=comma,x=time,y=prolonged_H1_relative] {\exampleoneplots/example1_five_interval_errors.csv};
\addlegendentry{$\lVert u_h(t) - u_H(t) \rVert_{H^1(\Omega)}/\lVert u_h(t)\rVert_{H^1(\Omega)}$}
\addplot[black,dotted,thick]
  table[col sep=comma,x=time,y=full_fine_H1_relative] {\exampleoneplots/example1_five_interval_errors.csv};
\addlegendentry{$\lVert u_h(t) - u_H^\textup{cor}(t) - p_h^{\rm r}(t) \rVert_{H^1(\Omega)}/\lVert u_h(t)\rVert_{H^1(\Omega)}$}
\end{axis}
\end{tikzpicture}
\caption{Relative $H^1(\Omega)$ errors at times $t$ in Example 1.}
\label{fig:example1FiveSlabErrors}
\end{figure}

\pgfplotsset{
  example CN/.style={
    orange,dashed,thick,mark=triangle*,mark size=2.5pt,
    mark options={solid,sharp corners,draw=orange,fill=white}
  }
}

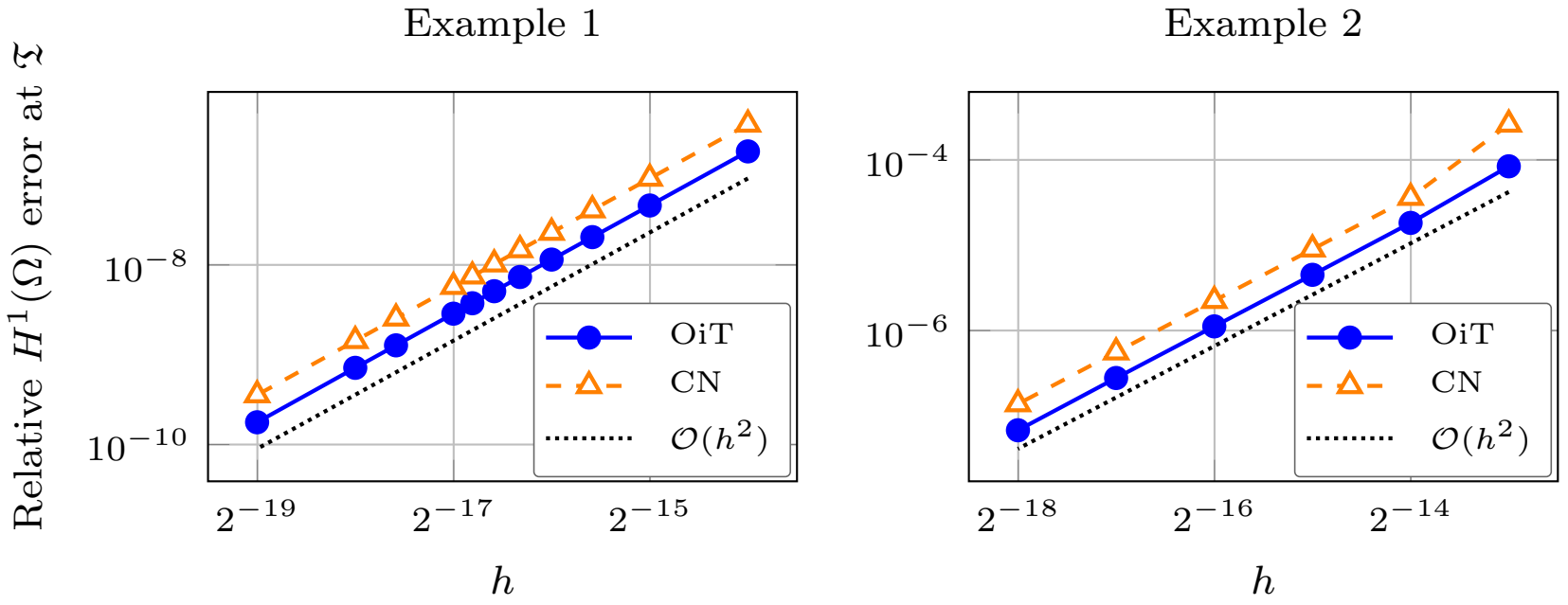
\begin{figure}[tbp]
\centering
\setlength{\abovecaptionskip}{2pt}
\newcommand{\plotconvergence}[1]{%
  \pgfplotstableread[col sep=comma]{#1}\convdata
  \pgfplotstablegetelem{0}{dt_fine}\of\convdata
  \edef\hrefstep{\pgfplotsretval}%
  \pgfplotstablegetelem{0}{final_H1_space_relative}\of\convdata
  \edef\errref{\pgfplotsretval}%
  \addplot[blue,thick,mark=*]
    table[x=dt_fine,y=final_H1_space_relative] {\convdata};
  \addplot[example CN]
    table[x=dt_fine,y=CN_final_H1_space_relative] {\convdata};
  \addplot[black,densely dotted,thick,no marks]
    table[x=dt_fine,
      y expr={0.5*\errref*(\thisrow{dt_fine}/\hrefstep)^2}]
    {\convdata};
  \legend{OiT,CN,$\mathcal O(h^2)$}
}
\begin{tikzpicture}[
  trim left={([xshift=-3.8em]group c1r1.west)},
  trim right={(group c2r1.east)}
]
\begin{groupplot}[
  example one row,
  group style={group size=2 by 1,horizontal sep=1.2cm},
  xlabel={$h$},xmode=log,log basis x=2,ymode=log,
  legend columns=1,
  legend style={
    at={(0.99,0.01)},anchor=south east,
    font=\tiny,cells={anchor=west},
    draw=black!60,line width=0.3pt,fill=white,
    inner sep=2pt,rounded corners=1pt
  }
]
\nextgroupplot[title={Example 1},
  ylabel={Relative $H^1(\Omega)$ error at $\mathfrak T$}]
\plotconvergence{results/example1_final_time_convergence.csv}
\nextgroupplot[title={Example 2}]
\plotconvergence{results/example2_eps12_final_time_convergence.csv}
\end{groupplot}
\end{tikzpicture}
\caption{Convergence history in Example~1 (left) and Example~2 (right).}
\label{fig:example1SpacetimeConvergence}
\end{figure}

\begin{figure}[tbp]
\centering
\setlength{\abovecaptionskip}{2pt}
\begin{tikzpicture}[
  trim left={([xshift=-3.8em]group c1r1.west)},
  trim right={(group c2r1.east)}
]
\begin{groupplot}[
  example one row,
  group style={group size=2 by 1,horizontal sep=1.2cm},
  xmode=log,log basis x=2,ymode=log
]
\nextgroupplot[
  xlabel={MPI processes},ylabel={Wall time (s)},
  xtick=data,xticklabels={192,384,768,1536},ytick=data,
  log ticks with fixed point,/pgf/number format/precision=0,
  legend to name=exampleone-scaling-runtime,legend columns=4,
  legend style={font=\footnotesize,draw=none}
]
\addplot[blue,thick,mark=*]
  table[col sep=comma,x=ranks,y=total_seconds] {\strongcsv};
\addlegendentry{OiT (MPI)}
\addlegendimage{line legend,example CN}
\addlegendentry{CN (1 core)}
\addplot[black,densely dotted,thick,no marks]
  table[col sep=comma,x=ranks,
    y expr={\strongtotal*\strongbaseline/\thisrow{ranks}}] {\strongcsv};
\addlegendentry{Ideal strong scaling}
\addlegendimage{line legend,black,dashdotted,thick,no marks}
\addlegendentry{Slope $-1$}

\nextgroupplot[xlabel={$h$},log basis y=2]
\addplot[blue,thick,mark=*]
  table[col sep=comma,x expr={2/\thisrow{fine_intervals}},
    y=total_seconds] {\weakcsv};
\addplot[example CN]
  table[col sep=comma,x expr={2/\thisrow{fine_intervals}},
    y=crank_nicolson_loop_seconds] {\weakcsv};
\addplot[black,dashdotted,thick,no marks]
  table[col sep=comma,x expr={2/\thisrow{fine_intervals}},
    y expr={0.0004*\thisrow{fine_intervals}/2}] {\weakcsv};
\end{groupplot}
\end{tikzpicture}
\par\smallskip
\pgfplotslegendfromname{exampleone-scaling-runtime}
\caption{Strong scaling of OiT (left) and wall time of OiT and CN
as a function of the time step size~$h$ (right) in Example~1.}
\label{fig:example1ScalingAndRuntime}
\end{figure}
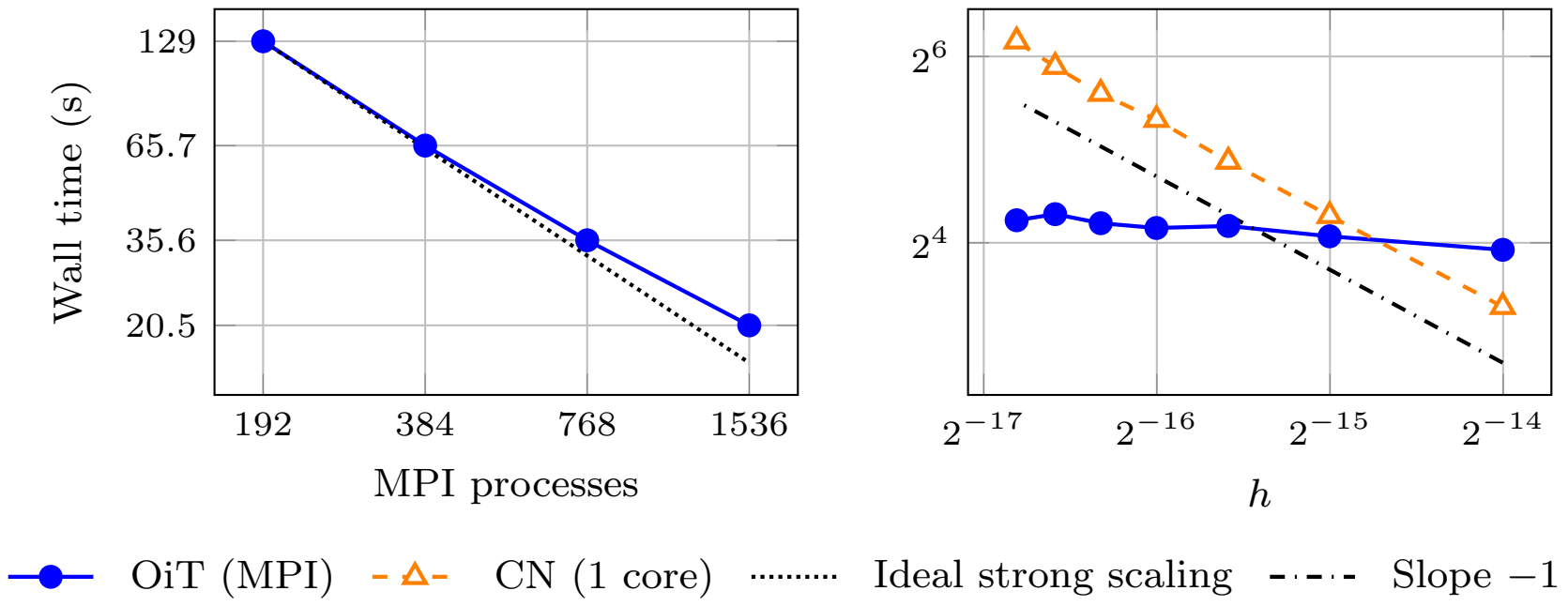

\subsection*{Example 1}
Let~${\epsilon_{\mathfrak a}}\coloneqq 2^{-14}$, $J \coloneqq (0,2)$,  and $\Omega \coloneqq (0,1)$. We define the initial condition $u_0\coloneqq 0$, the right-hand side $f(t,x)\coloneqq\sin(\pi x)$, and the coefficient
\begin{align*}
{\mathfrak a}(t,x)\coloneqq\frac54+\Bigl(\frac14+\frac{2\alpha(t)-1}{2}\Bigr)\frac{\cos(\pi t)\cos(2\pi x)+\sin(\pi t)\cos(4\pi x)}{\sqrt2}.
\end{align*}%
We compare our OiT approximation with the fine-scale solution $u_h \in X_h$ in \eqref{eq:DiscrVarProb} with $\delta \coloneqq  2^{-7}$, $h \coloneqq 2^{-17}$, and $H \coloneqq 2^{-10}$.

Figure~\ref{fig:example1FiveSlabErrors} displays the corresponding relative $H^1(\Omega)$ errors over five coarse time steps starting at $t = 1/2$. The orange line displays the error of $u_H \in X_H$, the blue line displays the error of the corrected function $u_H^\textup{cor} \in X_h$, the $X_h$-component of $z_H^\textup{cor}=(1-\mathcal C)z_H\in Z_H^\textup{cor}$, and the black line displays the error of $u_H^\textup{cor}+p_h^{\rm r}$, where $p_h^{\rm r}(t)$ denotes the $X_h$-component of $p_h^{\rm r}$ from \eqref{eq:def_Pr}.
The figure shows that the errors at the coarse time nodes are at the level of the solver tolerance.
Between the coarse ones, the fine-space corrected OiT solution $u_H^\textup{cor}$ performs better than $u_H$ in the sense that its error is by about two orders of magnitude smaller. OiT reproduces with $u_H^\textup{cor}+p_h^{\rm r}$ the fine-scale solution $u_h$ up to the tolerances of the iterative solvers, with relative errors below $3\cdot10^{-13}$ at all times.
Figure~\ref{fig:example1SpacetimeConvergence} displays the convergence in the relative spatial errors at the final time~$\mathfrak T$ in the $H^1(\Omega)$ norm of OiT (blue) and CN (orange). The spatial discretization uses~$\delta = 2^{-9}$ and for all OiT computations the coarsening factor~$H/h = 128$ is kept constant. The time mesh size reported for OiT on the $x$-axis corresponds to the fine mesh size~$h$. The reference is the solution obtained by running CN with~$105 \cdot 2^{17}$ time steps. Both methods exhibit second-order convergence in the plotted range, with OiT having a smaller error (about twice as good). Experiments not displayed in this paper have shown that the second-order convergence holds in the space-time norm~$L^2(J,H^1(\Omega))$ as well.

Figure~\ref{fig:example1ScalingAndRuntime} shows how OiT scales in terms of parallelization. All computations for this figure use~$\delta = 2^{-9}$. The left panel depicts the strong scaling, where the fine mesh size~$h = 1/(3\cdot 2^{15})$ is kept constant. The $x$-axis indicates the number of MPI processes and thus the number of CPU cores allocated to the computation. The $y$-axis shows the total compute time of the method including setup times for the solvers. The dotted line depicts the optimal scaling, which is almost matched by our OiT implementation. 
The plot on the right-hand side compares the runtime of a single-process CN with OiT for various step sizes, where we allocated one processor per coarse time slab and kept the coarsening factor~$H/h = 128$.
Note that the single-threaded CN is intentional and consistent: Both methods use serial spatial computations in this test.
In fact, we did not observe improvements in our CN implementation when more than a single thread was given. 
For all computations, the number of required MINRES iterations was between~56 and~72.

\subsection*{Example 2: 2D in space}
We set~${\epsilon_{\mathfrak a}}=2^{-12}$ and~$\alpha$ as before, and use the notation~$x \coloneqq (x_1,x_2)$ for~$x \in \Omega \coloneqq (0,1)^2$.  The time interval is~$J \coloneqq (0,1)$. The initial condition, coefficient, and right-hand side are defined as
\begin{align*}
    u_0(x)\coloneqq 0, \mkern12mu {\mathfrak a}_2(t,x)\coloneqq\frac54+\frac34(2\alpha(t)-1)\sin(\pi x_1)\sin(\pi x_2), \mkern12mu \text{and} \mkern12mu
    f_2(t,x)\coloneqq 1.
\end{align*}
We set the spatial mesh size to~$\delta \coloneqq 2^{-6}$ for this example.
The plot on the right of Figure~\ref{fig:example1SpacetimeConvergence} shows the convergence of OiT compared to CN analogously to the left-hand side plot. Here, the reference solution is obtained using CN with~$h = 2^{-21}$ and we use~$H = 128h$. The plot shows second order convergence for both methods. Auxiliary scaling tests for 2D confirmed that the runtime of OiT behaves as in 1D. That is, it stays roughly constant as long as there are enough processors available to allocate one for each coarse slab. Also, the space-time errors show order two convergence in auxiliary results. Similar to Example 1, the stopping criterion was satisfied after 50 to 70 MINRES iterations. 

\section{Conclusion}
We used techniques from the localized orthogonal decomposition (LOD) method to design a solver for parabolic PDEs that combines a coarse global solve with local fine-scale corrections. Unlike typical LOD methods, solving the fine-scale corrections by pre-computed basis functions is impractical, as we cannot localize the corrections in space. Instead, we include the correction operator into our linear system, resulting in an iterative solver that combines global coarse and local fine scale operations. 
Our solver is based on the MINRES scheme and a variational formulation for the heat equation. The approach, however, has potential to generalize to other solvers and variational problems. 
Although algebraically our method can be seen as static condensation, the theoretical foundation of the LOD allows us to detect the stability properties of the resulting condensed systems and so leads to  spectrally equivalent preconditioners. 
Hence, the iteration numbers of the resulting iterative scheme are uniformly bounded independent of the underlying discretization, fine time step, and coarse time step. Numerical experiments confirm the theoretical results and particularly show that the method scales very well with parallelization.

\section*{Acknowledgments}
The research of J.~Storn was funded by the Deutsche Forschungsgemeinschaft (DFG, German Research Foundation) -- SFB 1283/2 2021 -- 317210226. R.~Maier and M.~Crocoll acknowledge funding by the DFG -- Project-ID 545165789.
Parts of this work were conducted during the authors' stay at the
Hausdorff Research Institute for Mathematics funded by the DFG under Germany's Excellence Strategy -- EXC-2047/2 -- 390685813.
The authors gratefully acknowledge the computing time made available to them on the high-performance computer HoreKa 2 at the National High-Performance Computing Center NHR@KIT. This center is jointly supported by the Federal Ministry of Research, Technology and Space and the state governments participating in the National High-Performance Computing (NHR) joint funding program (https://go-nhr.de/our-partners). The authors acknowledge support by the state of Baden-W\"urttemberg through bwHPC.

We thank our colleague Tim Buchholz for the fruitful discussion about the solver for the local problems. Further, we thank the research group IANM3 at KIT for including us in their computing project.

Anthropic's Claude and OpenAI's ChatGPT proposed the preconditioners described in Sections~\ref{subsec:equivalentRieszMap} and~\ref{subsec:RieszRealization} and drafted a first version of the corresponding text. Both tools, together with OpenAI's Codex, were also used for the implementation of the method and the linguistic and mathematical revision of the manuscript. The authors reviewed all AI-generated content, revised it where necessary, and take full responsibility for the manuscript.

\newcommand{\etalchar}[1]{$^{#1}$}

\end{document}